\documentclass[reqno]{amsart}

\usepackage[left=2cm,right=2cm,top=3cm,bottom=3cm]{geometry}
\usepackage{amssymb,mathtools}
\usepackage{cite}
\usepackage{tikz-cd}
\usepackage[colorlinks=true,allcolors=black]{hyperref}
\numberwithin{equation}{section}
\newtheorem*{maintheorem}{Main Theorem}
\newtheorem*{hkcorollary}{Corollary}
\newtheorem{theorem}{Theorem}[section]
\newtheorem{proposition}[theorem]{Proposition}
\newtheorem{corollary}[theorem]{Corollary}
\newtheorem{lemma}[theorem]{Lemma}
\theoremstyle{definition}
\newtheorem{definition}[theorem]{Definition}
\newtheorem{example}[theorem]{Example}

\newcommand{\g}{\mathfrak g}
\newcommand{\lev}{\mathfrak l}
\newcommand{\p}{\mathfrak p}
\newcommand{\un}{\mathfrak u}
\newcommand{\C}{\mathbb C}
\newcommand{\Z}{\mathbb Z}
\newcommand{\pair}[2]{\langle #1,#2\rangle}
\newcommand{\dd}{\mathrm d}
\newcommand{\SL}{\mathrm{SL}}
\newcommand{\slie}{\mathfrak{sl}}
\DeclareMathOperator{\ad}{ad}
\DeclareMathOperator{\Ad}{Ad}
\DeclareMathOperator{\Hom}{Hom}
\DeclareMathOperator{\End}{End}
\newcommand{\arxiv}[1]{\href{https://arxiv.org/abs/#1}{\mbox{arXiv:#1}}}

\title[Equivariant Slodowy slices, parabolic base affine spaces, and hyperk\"ahler structures]{Equivariant Slodowy slices, parabolic base \\ affine spaces, and hyperk\"ahler structures}
\author{Peter Crooks}
\author{Yiannis Loizides}
\author{Maxence Mayrand}
\address[Peter Crooks]{Department of Mathematics and Statistics\\ Utah State University \\ 3900 Old Main Hill \\ Logan, UT 84322, USA}
\email{peter.crooks@usu.edu}
\address[Yiannis Loizides]{Department of Mathematical Sciences \\ George Mason University \\ 4400 University Drive \\ Fairfax, VA 22030, USA}
\email{y.loizide@gmu.edu}
\address[Maxence Mayrand]{D\'epartement de Math\'ematiques \\ Universit\'e de Sherbrooke \\ 2500 BD de L'Universit\'e\ \\ Sherbrooke, QC, J1K 2R1, Canada}
\email{maxence.mayrand@usherbrooke.ca}
\date{}

\begin{document}
	
	\begin{abstract}
		We use equivariant Slodowy slices to study the symplectic geometry of cotangent bundles of parabolic base affine spaces, with applications to the construction of hyperk\"ahler structures. Let $G$ be a connected complex semisimple group and $P\subsetneq G$ a parabolic subgroup with unipotent radical $U_P$. Fix a Levi factor $L$ of $P$, a parabolic subgroup $Q$ with Levi factor $L$, and a non-zero homogeneous element $e$ of positive degree in the standard even grading of $\g=\operatorname{Lie}(G)$ associated to $Q$ and $L$. We construct a $G$-equivariant algebraic symplectic morphism from an intrinsic, $G$-invariant, Zariski-open, dense subset $T^*(G/U_P)^\circ$ of $T^*(G/U_P)$ to an equivariant Slodowy slice associated to $e$. This morphism intertwines the moment maps for the respective $G$-actions and is \'etale precisely when $e$ is Richardson for $Q$. We show that one can choose $Q$ and $e$ to obtain an \'etale morphism if and only if $\operatorname{Lie}(L)$ is the degree-zero component of an even good grading of $\g$. In this case, we call $P$ \textit{good}. We classify the conjugacy classes of good parabolic subgroups in each Lie type. As a corollary, we use Bielawski's metric to equip $T^*(G/U_P)^\circ$ with a compatible hyperk\"ahler structure whenever $P$ is good. A compact real form of $G$ acts in a tri-Hamiltonian fashion for this structure. This is consistent with the Coulomb branch conjectures of Bourget--Dancer--Grimminger--Hanany--Zhong, as well as Gannon and Webster's identification of the affinization of $T^*(G/U_P)$ as a Coulomb branch for $G=\SL_n$.
	\end{abstract}
	\maketitle
	
	\setcounter{tocdepth}{2}
	{\addtolength{\baselineskip}{-0.9pt}\tableofcontents}
	
	\section{Introduction}
	
	\subsection{Motivation and context}
	\enlargethispage{1.5\baselineskip}
	There is a rich history of hyperk\"ahler structures in semisimple Lie theory \cite{BiquardNahm,BiquardTwistors,BiquardGauduchon,BiswasWong,Burns,KronheimerCoadjoint,KronheimerNilpotent,Kovalev}. One example is Kronheimer's Nahm-theoretic construction of a hyperk\"ahler metric on the cotangent bundle of a connected complex semisimple group $G$ \cite{Kronheimer,DS}. A second example is related to the \textit{hyperk\"ahler implosion} program of Dancer--Kirwan--Swann \cite{DKS,DHK,DKR}: they give a quiver-theoretic construction of a hyperk\"ahler metric on $T^*(\SL_n/U)$, where $U\subset\SL_n$ is a maximal unipotent subgroup \cite{DKS}. In \cite{CMImplosion}, the first and third authors equip the affinization of $T^*(G/U)$ with a stratified hyperk\"ahler structure for any connected complex semisimple group $G$ and maximal unipotent subgroup $U\subset G$. Since the open stratum contains $T^*(G/U)$ as an open subset, it follows that $T^*(G/U)$ is hyperk\"ahler. Our third example features a connected complex semisimple group $G$, parabolic subgroup $P\subset G$, and its unipotent radical $U_P\subset P$. The homogeneous space $G/U_P$ is called the \emph{parabolic base affine space} associated to $P$ \cite{Gannon}. For $G=\SL_n$ and $G=\mathrm{SO}_{2n}$, Bourget--Dancer--Grimminger--Hanany--Zhong conjecture that the affinization of $T^*(G/U_P)$ is the Coulomb branch of a quiver gauge theory \cite{BDGHZ}. Gannon and Webster establish this conjecture for $G=\SL_n$ \cite{GW}. As the smooth loci of Coulomb branches are expected to be hyperk\"ahler \cite{BFN,Kamnitzer}, these results and conjectures suggest that $T^*(G/U_P)$ is hyperk\"ahler in the aforementioned cases.
	
	Consider an arbitrary connected complex semisimple group $G$ and parabolic subgroup $P\subset G$. The question of whether $T^*(G/U_P)$ admits a hyperk\"ahler structure in this generality is one of the original motivations for this work. A more modest question is whether $T^*(G/U_P)$ admits a hyperk\"ahler structure on an open dense subset. Since an open dense subset of the parabolic base affine space $G/U_P$ is isomorphic to the product of an affine space and a torus, this turns out to have an underwhelming affirmative answer. The more natural question is whether a non-empty, Zariski-open, $G$-invariant subset of $T^*(G/U_P)$ is hyperk\"ahler in such a way that a compact real form of $G$ acts in a tri-Hamiltonian fashion \cite{Bielawski,CvP,DKM,DKR,DKS,DS,HKLR,Kronheimer}. This question motivates the construction in this manuscript.
	
	\subsection{Equivariant Slodowy slices and hyperk\"ahler structures}\label{subsec:slodowy-motivation}
	Equivariant Slodowy slices are a class of Hamiltonian $G$-varieties that arise naturally in both symplectic and hyperk\"ahler geometry. Our interest in the latter aspect of these varieties has its origins in the work of Bielawski. Write $\g\coloneqq\operatorname{Lie}(G)$. Bielawski considers an $\slie_2$-triple $(e,h,f)\in\g^{\times 3}$ and its Slodowy slice $e+\g_f\subset\g$ \cite{Bielawski,Slodowy}, where $\g_f$ is the centralizer of $f$ in $\g$. By means of the left trivialization and Killing form, $G\times (e+\g_f)$ is a symplectic subvariety of $T^*G=G\times\g$ \cite{CGL,CvP}. Bielawski uses Nahm's equations to equip the \textit{equivariant Slodowy slice} $G\times (e+\g_f)$ with a hyperk\"ahler metric for which a maximal compact subgroup $K\subset G$ acts in a tri-Hamiltonian fashion \cite{Bielawski,BielawskiOrbits}. On the other hand, suppose that $K$ acts on a hyperk\"ahler manifold $M$ in a tri-Hamiltonian fashion with complex moment map $\mu_{\C}:M\longrightarrow\g$, where we identify $\g^*$ with $\g$ by means of the Killing form. \begingroup
	Suppose that the action of $K$ extends to a holomorphic action of $G$ and that the K\"ahler form associated to the first complex structure on $M$ admits a global K\"ahler potential bounded below on each $G$-orbit. Bielawski proves that the hyperk\"ahler quotient of $M\times(G\times(e+\g_f))$ by the diagonal action of $K$ at level zero is biholomorphic to $\mu_{\C}^{-1}(e+\g_f)$ \cite{Bielawski}, \cite[Theorem~1.2]{BielawskiOrbits}. In the setting of \cite[Theorem~4.5]{CvP}, the resulting metric on $\mu_{\C}^{-1}(e+\g_f)$ is compatible with the restriction of the holomorphic symplectic form on $M$.\endgroup{}
	
	Bielawski's results imply the existence of hyperk\"ahler structures in many Lie-theoretic contexts. They recover the hyperk\"ahler metric on the Atiyah--Hitchin manifold and give hyperk\"ahler metrics on open subsets of Hilbert schemes of points on surfaces \cite{BielawskiOrbits}. Another example is that one can use Bielawski's results to equip the universal centralizer of $G$ with a hyperk\"ahler structure \cite{Bielawski,CrooksToda}. While \cite{CrooksToda} treats the case in which $G$ is of adjoint type, the general case follows by pulling back the hyperk\"ahler structure along the finite \'etale morphism of universal centralizers induced by $G\longrightarrow G_{\mathrm{ad}}$. A third example concerns the cotangent bundle of the parabolic base affine space $G/U_P$. Let $\widetilde{\mu}_P:T^*(G/U_P)\longrightarrow\g$ be the moment map for the cotangent lift of left multiplication by $G$ on $G/U_P$. Fix a principal $\mathfrak{sl}_2$-triple $(e,h,f)\in\g^{\times 3}$. Gannon identifies $\widetilde{\mu}_P^{-1}(e+\g_f)\subset T^*(G/U_P)$ with an equivariant Slodowy slice for the reductive group $P/U_P$ \cite{Gannon}. Bielawski's results now imply that $\widetilde{\mu}_P^{-1}(e+\g_f)$ is hyperk\"ahler \cite{BielawskiOrbits}, and are consistent with $T^*(G/U_P)$ being hyperk\"ahler.
	
	A second relationship between equivariant Slodowy slices and the cotangent bundles of parabolic base affine spaces arises from the work of Ginzburg and Kazhdan \cite{GK}. To this end, suppose that $G$ is of adjoint type. Suppose also that $P=B$ is a Borel subgroup with unipotent radical $U\coloneqq U_P$. Choose an opposite Borel subgroup $\overline B$ and write $\overline U\coloneqq U_{\overline B}$ for its unipotent radical. Ginzburg and Kazhdan construct the Miura correspondence, a Lagrangian correspondence between the cotangent bundle of the base affine space $G/U$ and a twisted cotangent bundle of $G/\overline U$ \cite{GK}. The twisted cotangent bundle in question identifies with the equivariant principal Slodowy slice $G\times(e+\g_f)$ \cite{GK}. In particular, the Miura correspondence may be viewed as a Lagrangian correspondence between $T^*(G/U)$ and $G\times(e+\g_f)$.

	\subsection{The symplectic morphism to an equivariant Slodowy slice}\label{subsec:morphism-intro}
	Let $P$ be any parabolic subgroup of a connected complex semisimple group $G$, and consider the associated parabolic base affine space $G/U_P$. Fix a Levi factor $L\subset P$, and write $\lev\subset\p\subset\g$ for the Lie algebras of $L\subset P\subset G$. Let $\g_x$ denote the centralizer of $x\in\g$, and consider the open dense subvariety
	\begin{equation}\label{eq:levi-slice}
		\lev^{\circ}\coloneqq\{x\in\lev:\g_x\subset\lev\}
	\end{equation}
	of $\lev$. Let $\pi_{\lev}:T^*(G/U_P)\longrightarrow\lev$ be the morphism induced by the projection $\p\longrightarrow\lev$ along $\un_P\coloneqq\operatorname{Lie}(U_P)$ in the presentation $T^*(G/U_P)=G\times_{U_P}\p$. Set
	\[
	T^*(G/U_P)^\circ\coloneqq\pi_{\lev}^{-1}(\lev^{\circ}).
	\]
	This $G\times L$-invariant, Zariski-open, dense subset of $T^*(G/U_P)$ is independent of the choice of Levi factor $\lev\subset\p$. Write $\langle\cdot,\cdot\rangle$ for the Killing form on $\g$ and use it to identify $\g^*$ with $\g$. The left trivialization $T^*G\cong G\times\g^*$ then identifies $T^*G$ with $G\times\g$. By the work of the first two authors and Goldin, $G\times\lev^\circ$ is a holomorphic symplectic subvariety of $T^*G$ \cite{CGL}. Write $[g:x]$ for the class of $(g,x)$ in $G\times_{U_P}\p$. The Levi factor $L$ gives a $G$-equivariant symplectomorphism
	\[
	\iota_P:G\times\lev^\circ\longrightarrow T^*(G/U_P)^\circ,\qquad (g,x)\longmapsto[g:x].
	\]

	\begingroup
	Our aim is to construct a $G$-equivariant symplectic morphism from $T^*(G/U_P)^\circ$ to an equivariant Slodowy slice. In light of the symplectomorphism $\iota_P$, it suffices to construct such a morphism from $G\times\lev^\circ$. For the remainder of this section, suppose that $P\ne G$. Our construction involves a second parabolic subgroup $Q\subset G$ with Levi factor $L$ and unipotent radical $U_Q$. While one may take $Q=P$, the freedom to vary $Q$ becomes important when we ask whether our construction can yield an \'etale $G$-equivariant symplectic morphism from $T^*(G/U_P)^\circ$ to an equivariant Slodowy slice.

	Write $\mathfrak q\coloneqq\operatorname{Lie}(Q)$ and $\un_Q\coloneqq\operatorname{Lie}(U_Q)$. Choose a Cartan subalgebra of $\lev$ and a Borel subalgebra of $\mathfrak q$ containing this Cartan subalgebra. The \emph{standard even grading} $\g=\bigoplus_{j\in\Z}\g(j)$ associated to $Q$ and $L$ assigns degree zero to the simple roots of $\lev$ and degree two to the remaining simple roots of $\g$. In particular, $\g(j)=0$ for all odd $j\in\Z$, and
	\[
	\g(0)=\lev,\qquad \mathfrak q=\bigoplus_{j\geq0}\g(j),\qquad\text{and}\qquad \un_Q=\bigoplus_{j>0}\g(j).
	\]

	Let $d$ be a positive even integer and fix a non-zero element $e\in\g(d)$. In particular, $e$ is nilpotent. By the graded Jacobson--Morozov theorem~\cite[Proposition~32.1.7]{TauvelYu}, we may complete $e$ to a \emph{homogeneous} $\slie_2$-triple $(e,h,f)\in\g^{\times 3}$; this is a triple for which $h\in\g(0)$ and $f\in\g(-d)$. \endgroup
	The cotangent lift of left translation on $G$ acts on $G\times\g$ by $a\cdot(g,y)\coloneqq(ag,y)$ for all $a\in G$ and $(g,y)\in G\times\g$. It therefore preserves the symplectic subvarieties $G\times\lev^\circ$ and $G\times(e+\g_f)$. The moment map $(g,y)\mapsto\Ad_g y$ restricts to a moment map $\mu_\lev$ (resp. $\mu_{e+\g_f}$) on $G\times\lev^\circ$ (resp. $G\times(e+\g_f)$). Composing  $\mu_\lev$ with $\iota_P^{-1}$ gives the restriction of $\widetilde{\mu}_P$ to $T^*(G/U_P)^\circ$. In other words, we have the moment maps
	\begin{equation}\label{eq:main-moment-maps}
		\begin{aligned}
			\mu_{\lev}&:G\times\lev^\circ\longrightarrow\g, & (g,x)&\longmapsto\Ad_g x,\\
			\mu_{e+\g_f}&:G\times(e+\g_f)\longrightarrow\g, & (g,s)&\longmapsto\Ad_g s,\\
			\text{and}\qquad \mu_P&:T^*(G/U_P)^\circ\longrightarrow\g, & [g:x]&\longmapsto\Ad_g x.
		\end{aligned}
	\end{equation}

	To describe when our morphism is \'etale, recall that $e\in\un_Q$ is a \emph{Richardson element for $Q$} if its $Q$-orbit is open and dense in $\un_Q$. We also recall the following definition of Elashvili and Kac \cite{EK}: a $\Z$-grading $\g=\bigoplus_j\g(j)$ is \emph{good} for $e\in\g(2)$ if $\ad_e:\g(j)\longrightarrow\g(j+2)$ is injective for $j\leq-1$ and surjective for $j\geq-1$. We allow $e=0$ in this definition. A grading is \emph{even} if $\g(j)=0$ for every odd $j$. We call $P$ \emph{good} if a Levi factor of $\p$ arises as the degree-zero component of an even good grading of $\g$.

	\begingroup
	\begin{maintheorem}
		Let $P\subsetneq G$ be a parabolic subgroup with Levi factor $L$. Let $Q\subset G$ be a parabolic subgroup with Levi factor $L$, and write $\g=\bigoplus_{j\in\Z}\g(j)$ for the standard even grading associated to $Q$ and $L$. Fix a positive even integer $d$ and a non-zero element $e\in\g(d)$. Complete $e$ to a homogeneous $\slie_2$-triple $(e,h,f)$. Then the following hold.
		\begin{itemize}
			\item[\textup{(i)}] There is a $G$-equivariant algebraic symplectic morphism $\phi$ from $G\times\lev^\circ$ to the equivariant Slodowy slice $G\times(e+\g_f)$ satisfying $\mu_{e+\g_f}\circ\phi=\mu_{\lev}$. The composition
			\[
			\Phi_P\coloneqq\phi\circ\iota_P^{-1}:T^*(G/U_P)^\circ\longrightarrow G\times(e+\g_f)
			\]
			is a $G$-equivariant algebraic symplectic morphism satisfying $\mu_{e+\g_f}\circ\Phi_P=\mu_P$.
			\item[\textup{(ii)}] The morphism $\Phi_P$ is \'etale if and only if $e$ is Richardson for $Q$. This is equivalent to the equality $\dim\lev=\dim\g_f$. It is also equivalent to requiring that $d=2$ and that the standard even grading associated to $Q$ and $L$ be good for $e$.
			\item[\textup{(iii)}] The parabolic subgroup $P$ is good if and only if one can choose $Q$, $d$, and $e$ as above so that the morphism $\Phi_P$ constructed in \textup{(i)} is \'etale.
		\end{itemize}
	\end{maintheorem}

	While $T^*(G/U_P)^\circ$ is independent of the choice of Levi factor, our notation for $\iota_P$ suppresses its dependence on $L$. We similarly suppress the dependence of $\phi$ and $\Phi_P$ on $L$, $Q$, and the homogeneous $\slie_2$-triple $(e,h,f)$.

	It is worth emphasizing that part~\textup{(i)} of the Main Theorem places no restriction on the proper parabolic subgroup $P$. Suppose that $G$ is simple. For every proper parabolic subgroup $P\subsetneq G$, we may take $Q=P$ and choose $e$ to be a highest-root vector. The highest root has positive degree in the standard even grading associated to $P$ and $L$, as each simple root occurs in its expression as a sum of simple roots. Part~\textup{(i)} thus gives a symplectic morphism from $T^*(G/U_P)^\circ$ to the equivariant Slodowy slice associated to the minimal non-zero nilpotent orbit. In Section~\ref{subsec:so-seven-example}, we give an example in which the resulting morphism is a holomorphic symplectic immersion of complex codimension four and $P$ is not good.
	\endgroup

	\begingroup
	Part~\textup{(ii)} of the Main Theorem admits an interpretation in terms of nilpotent orbits. Let $e_Q\in\un_Q$ be a Richardson element for $Q$. Since $\Phi_P=\phi\circ\iota_P^{-1}$, it follows from the calculation in Section~\ref{subsec:symplectic-map} that the complex codimension of the holomorphic symplectic immersion~$\Phi_P$~is
	\[
	\dim\g_f-\dim\lev=\dim(Ge_Q)-\dim(Ge).
	\]
	In other words, the complex codimension of $\Phi_P$ is the codimension of $Ge$ in $\overline{Ge_Q}$.

	Part~\textup{(iii)} of the Main Theorem leads us to consider the problem of classifying good parabolic subgroups. This problem is closely related to the classification of nice parabolic subalgebras undertaken by Baur and Wallach \cite{BW,BWe}. Indeed, $P$ is good if and only if a Levi factor of $P$ occurs as a Levi factor of a parabolic subgroup having nice Lie algebra. We use this observation to classify the good standard parabolic subgroups in each simple Lie type. For the classical Lie types, we also record the limiting proportion of good standard parabolic subgroups as the rank tends to infinity.
	\endgroup

	We now illustrate a subtlety involved in the construction of $\phi$ in the Main Theorem. Suppose that $P=B$ is a Borel subgroup with Lie algebra $\mathfrak b\coloneqq\operatorname{Lie}(B)$. It follows that $\lev$ is a Cartan subalgebra $\mathfrak t\subset\g$, and that $\lev^{\circ}=\mathfrak t^\circ$ is the complement of the root hyperplanes in $\mathfrak t$. Set $\mathfrak t_{\mathrm{reg}}\coloneqq\mathfrak t^\circ$. Fix a principal $\slie_2$-triple $(e,h,f)\in\g^{\times 3}$ with $e$ in the nilpotent radical of $\mathfrak b$ and $h\in\mathfrak t$. For $x\in\mathfrak t_{\mathrm{reg}}$, let $s(x)$ be the unique element of the Slodowy slice $e+\g_f$ conjugate to $x$. Kostant's section of the adjoint quotient gives an \'etale morphism $x\mapsto s(x)$ on $\mathfrak t_{\mathrm{reg}}$ \cite{Kostant}. It turns out that the product morphism
	\[
	G\times\mathfrak t_{\mathrm{reg}}\longrightarrow G\times(e+\g_f),\qquad (g,x)\longmapsto(g,s(x))
	\]
	does not respect the holomorphic symplectic forms on its domain and codomain. The situation is even more delicate for an arbitrary parabolic subgroup $P\subset G$, where there is no obvious analogue of the morphism $s:\mathfrak t_{\mathrm{reg}}\longrightarrow e+\g_f$.
	
	Let us return to the setting of the Main Theorem. The construction of $\phi$ involves modifying both coordinates of $(g,x)\in G\times\lev^\circ$. We first conjugate $x$ to $e+x$ by an element of $U_Q$. A slice isomorphism adapted to the homogeneous triple $(e,h,f)$ then allows us to conjugate $e+x$ into $e+\g_f$. These two conjugations give an algebraic morphism $m:\lev^\circ\longrightarrow G$ with the following two properties: $\Ad_{m(x)}x\in e+\g_f$ for all $x\in\lev^\circ$, and the morphism
	\[
	\phi:G\times\lev^\circ\longrightarrow G\times(e+\g_f),\qquad
	(g,x)\longmapsto\bigl(gm(x)^{-1},\Ad_{m(x)}x\bigr)
	\]
	is as advertised in the Main Theorem. In other words, $\phi$ is obtained by applying the cotangent lift of right translation by $m(x)^{-1}$ to each $(g,x)\in G\times\lev^\circ$. While the action of each element of $G$ preserves the canonical symplectic form on $T^*G$, the dependence of $m(x)$ on $x$ makes the symplecticity of $\phi$ less immediate.

	\subsection{A hyperk\"ahler corollary}
	Retain the notation and hypotheses of the Main Theorem. Let $K\subset G$ be a maximal compact subgroup. Consider the morphism $\Phi_P=\phi\circ\iota_P^{-1}:T^*(G/U_P)^\circ\longrightarrow G\times(e+\g_f)$ of Section~\ref{subsec:morphism-intro}. The holomorphic symplectic form on the equivariant Slodowy slice $G\times(e+\g_f)$ is the restriction of the canonical holomorphic symplectic form on $T^*G$. By the Main Theorem, the pullback of the form on the slice along $\Phi_P$ is the canonical holomorphic symplectic form on $T^*(G/U_P)$ restricted to $T^*(G/U_P)^\circ$. Suppose now that $\dim\lev=\dim\g_f$. Choose Bielawski's hyperk\"ahler structure on $G\times(e+\g_f)$ for which left multiplication by $K$ on the first factor is tri-Hamiltonian, as in Section~\ref{subsec:bielawski}. The morphism $\Phi_P$ is then \'etale, implying that this structure pulls back to a hyperk\"ahler structure on $T^*(G/U_P)^\circ$ compatible with the restricted canonical holomorphic symplectic form \cite{Bielawski,BielawskiOrbits}.

	Consider the action of $K$ on $T^*(G/U_P)^\circ$ obtained by restricting the cotangent lift of left multiplication by $K$ on $G/U_P$. Since $\Phi_P$ is $G$-equivariant, the three moment maps for the action of $K$ on $G\times(e+\g_f)$ pull back along $\Phi_P$ to moment maps for this action. Part~\textup{(iii)} of the Main Theorem therefore gives the following corollary.
	\begin{hkcorollary}
		Let $P\subsetneq G$ be a good parabolic subgroup with Levi factor $L\subset P$, and fix a maximal compact subgroup $K\subset G$. Then the following hold.
		\begin{itemize}
			\item[\textup{(i)}] The $G\times L$-invariant, Zariski-open, dense subset $T^*(G/U_P)^\circ$ admits a hyperk\"ahler structure whose first complex structure is the given one and whose associated holomorphic symplectic form is the restriction of the canonical holomorphic symplectic form on $T^*(G/U_P)$.
			\item[\textup{(ii)}] The cotangent lift of left multiplication by $K$ on the parabolic base affine space $G/U_P$ restricts to a tri-Hamiltonian action on $T^*(G/U_P)^\circ$ for this structure.
		\end{itemize}
	\end{hkcorollary}

	\subsection{Organization}
	In Section~\ref{sec:chart}, we identify $G\times\lev^\circ$ symplectically with $T^*(G/U_P)^\circ$. In Section~\ref{sec:map}, we use a homogeneous nilpotent element to construct a symplectic morphism $\Phi_P$ from $T^*(G/U_P)^\circ$ to an equivariant Slodowy slice and determine when it is \'etale. We conclude Section~\ref{sec:map} by deriving the hyperk\"ahler corollary from the Main Theorem and the work of Bielawski. In Section~\ref{sec:classification}, we classify the good standard parabolic subgroups in every simple Lie type. We also record the limiting proportion of good standard parabolic subgroups in each classical Lie type as the rank tends to infinity. We conclude in Section~\ref{sec:examples} with an explicit calculation of $\phi$ in rank one, an example in type~$A$ involving a subregular nilpotent element, and a parabolic in $\mathfrak{so}_7$ for which the morphism is a holomorphic symplectic immersion of positive codimension.

    \subsection*{Acknowledgements} P.C. was supported by the National Science Foundation Grant DMS-2454103 and Simons Foundation Grant MP-TSM-00002292. M.M. acknowledges support from a Discovery Grant (RGPIN-2023-04587) from the Natural Sciences and Engineering Research Council of Canada (NSERC).

	\section{A symplectic open embedding}\label{sec:chart}
	
	Let $G$ be a connected complex semisimple group with Lie algebra $\g$. Fix a parabolic subgroup $P\subset G$ with unipotent radical $U_P$ and Levi factor $L\subset P$. Write $\lev$ for the Lie algebra of $L$. The purpose of this section is to identify $T^*(G/U_P)^\circ$ with $G\times\lev^\circ$ as a symplectic variety. In Section~\ref{subsec:lie-ingredients}, we define $\lev^\circ$ and use the left trivialization of $T^*G$ to describe $G\times\lev^\circ$ as a symplectic subvariety of $T^*G$. Section~\ref{subsec:open-embedding} uses symplectic reduction by $U_P$ to construct the $G\times L$-equivariant symplectic open embedding $\iota_P:G\times\lev^\circ\longrightarrow T^*(G/U_P)$. In Section~\ref{subsec:embedding-image}, we define $T^*(G/U_P)^\circ$ and determine the $U_P$-orbits through points of $\lev^\circ$. This identifies the image of $\iota_P$ with $T^*(G/U_P)^\circ$ and shows that it is independent of the choice of Levi factor.
	
	\subsection{Lie-theoretic ingredients}\label{subsec:lie-ingredients}
	Let $L_g$ denote left translation by $g\in G$. Use the Killing form $\pair{\cdot}{\cdot}$ on $\g$ to identify $\g^*$ with $\g$. The left trivialization $T^*G\cong G\times\g^*$ then gives an identification $T^*G=G\times\g$. A covector $\alpha_g\in T_g^*G$ corresponds to the pair $(g,x)\in G\times\g$ determined by
	\[
	\alpha_g(v_g)=\pair{x}{(\dd L_{g^{-1}})_g(v_g)}\qquad\text{for all }v_g\in T_gG.
	\]
	Write $(v_g,y)\in T_gG\times\g$ for a tangent vector at $(g,x)\in G\times\g$. The tautological one-form $\lambda$ on $T^*G$ is given by
	\begin{equation}\label{eq:taut}
		\lambda_{(g,x)}(v_g,y)=\pair{x}{(\dd L_{g^{-1}})_g(v_g)}.
	\end{equation}
	Our convention is to define the canonical holomorphic symplectic form on $T^*G$ by $\Omega\coloneqq-\dd\lambda$. We observe this convention for the symplectic form on an arbitrary cotangent bundle.

	Let the first factor of $G\times G$ act on $G$ by left multiplication, and the second by right multiplication by inverses. This gives the action
	\[
		(a,b)\cdot g=agb^{-1},\quad (a,b)\in G\times G,\quad g\in G.
	\]
	The cotangent lift is given in the left trivialization by
	\begin{equation}\label{eq:cotangent-lift-action}
		(a,b)\cdot(g,x)=(agb^{-1},\Ad_b x),\quad (a,b)\in G\times G,\quad (g,x)\in G\times\g=T^*G,
	\end{equation}
	and is Hamiltonian. The moment maps for the first and second factors are the respective components of the $G\times G$-moment map
	\begin{equation}\label{eq:cotangent-group-moment-map}
		T^*G=G\times\g\longrightarrow\g\oplus\g,\qquad (g,x)\longmapsto (\Ad_g x,-x).
	\end{equation}
	
	Write $\p\subset\g$ and $\un_P\subset\p$ for the Lie algebras of $P$ and $U_P$, respectively. The Levi decomposition gives $\p=\lev\oplus\un_P$.
	Let $G_x$ denote the stabilizer of $x\in\g$ under the adjoint action, and let $\g_x$ be its Lie algebra. Consider the open dense subvariety of $\lev$ given by
	\[
		\lev^{\circ}\coloneqq\{x\in\lev:\g_x\subset\lev\}.
	\]
	Choose $z$ in the center of $\lev$ such that $\g_z=\lev$. Then $\lev^{\circ}$ is the natural slice $S_z$ at $z$, and hence a Poisson transversal in $\g$ by \cite[Proposition~6.13]{CGL}. It follows that $G\times \lev^{\circ}$ is a symplectic subvariety of $T^*G=G\times\g$ \cite[Main Theorem~2(iii)]{CGL}. This symplectic subvariety is invariant under the restriction of the Hamiltonian $G\times G$-action to $G\times L$.
	
	\subsection{The open embedding}\label{subsec:open-embedding}
	We now construct the open embedding announced at the beginning of Section~\ref{sec:chart}. A first step is to note that $\p$ is the annihilator of $\un_P$ under the Killing form. Applications of \eqref{eq:cotangent-lift-action} and \eqref{eq:cotangent-group-moment-map} now reveal that $G\times_{U_P}\p$ is the symplectic quotient of $T^*G=G\times\g$ by $U_P=\{1\}\times U_P\subset G\times G$ at level zero. We write $[g:y]\in G\times_{U_P}\p$ for the class of $(g,y)\in G\times\p$. Since $L$ normalizes $U_P$, $G\times_{U_P}\p$ carries the following residual Hamiltonian $G\times L$-action:
	\[
		(a,b)\cdot[g:y]=[agb^{-1}:\Ad_b y],\quad (a,b)\in G\times L,\quad [g:y]\in G\times_{U_P}\p.
	\]
	On the other hand, recall from Section~\ref{subsec:lie-ingredients} that $G\times G$ acts on $G$ by $(a,b)\cdot g=agb^{-1}$ for all $(a,b)\in G\times G$ and $g\in G$. The restriction of this action to $G\times L$ descends to the action
	\[
	(a,b)\cdot[g]=[agb^{-1}],\qquad (a,b)\in G\times L,\quad [g]\in G/U_P.
	\]
	Its cotangent lift is a Hamiltonian $G\times L$-action on $T^*(G/U_P)$. Note that the action of $G=G\times\{1\}\subset G\times L$ renders $T^*(G/U_P)$ a $G$-equivariant vector bundle over $G/U_P$. Since the Killing form identifies the fiber $(\g/\un_P)^*$ over $[1]\in G/U_P$ with $\un_P^\perp=\p$ as a $U_P$-module, the map
	\begin{equation}\label{eq:cotangent}
		G\times_{U_P}\p\longrightarrow T^*(G/U_P),\qquad [g:y]\longmapsto g\cdot y,
	\end{equation}
	is a $G$-equivariant isomorphism of vector bundles over $G/U_P$. The fact that \eqref{eq:cotangent} is a $G\times L$-equivariant symplectomorphism follows from \cite[Section~4.5]{CMTQFT} and the cotangent bundle reduction theorem at level zero \cite[Theorem~2.2.2]{MMOPR}. We henceforth use \eqref{eq:cotangent} to identify $G\times_{U_P}\p$ and $T^*(G/U_P)$ as Hamiltonian $G\times L$-varieties.

	Recall from Section~\ref{subsec:lie-ingredients} that the symplectic form on $G\times\lev^\circ$ is the restriction of the canonical holomorphic symplectic form $\Omega$ on $T^*G$. The following proposition shows that the quotient morphism $G\times\p\longrightarrow G\times_{U_P}\p$ restricts to a symplectic open embedding on $G\times\lev^\circ$.

	\begin{proposition}\label{prop:chart}
		Suppose that $\lev\subset\g$ is a Levi subalgebra. Let $\p\subset\g$ be a parabolic subalgebra of which $\lev$ is a Levi factor. Consider the Levi subgroup $L\subset G$ integrating $\lev\subset\p$ and parabolic subgroup $P\subset G$ integrating $\p$. The morphism
		\[\iota_P:G\times \lev^{\circ}\longrightarrow G\times_{U_P}\p=T^*(G/U_P),\quad (g,x)\mapsto[g:x]\] has the following properties.
		\begin{itemize}
			\item[\textup{(i)}] It is an open embedding.
			\item[\textup{(ii)}] It is $G\times L$-equivariant.
			\item[\textup{(iii)}] It pulls the canonical holomorphic symplectic form on $T^*(G/U_P)$ back to the restriction of the canonical holomorphic symplectic form on $T^*G=G\times\g$ to $G\times\lev^\circ$.
		\end{itemize}
	\end{proposition}
	
	\begin{proof}
		Part~\textup{(ii)} follows directly from the $G\times L$-actions on the domain and codomain. To prove \textup{(i)}, we first establish injectivity. Fix $x\in \lev^{\circ}$. As a closed subgroup of a complex unipotent group, $G_x\cap U_P$ is connected and therefore contained in the identity component $G_x^{\circ}$ of $G_x$. The defining condition $\g_x\subset\lev$ gives $G_x^{\circ}\subset L$. It follows that $G_x\cap U_P\subset L\cap U_P=\{1\}$. Suppose now that $\iota_P(g,x)=\iota_P(h,y)$ for $(g,x),(h,y)\in G\times\lev^\circ$. There exists $u\in U_P$ such that $h=gu^{-1}$ and $y=\Ad_u x$. Applying the $U_P$-invariant projection $\p\longrightarrow\lev$ along $\un_P$ to the second equality gives $y=x$. It follows that $u\in G_x\cap U_P=\{1\}$ and $g=h$. This proves that $\iota_P$ is injective.
		
		We next show that $(\dd\iota_P)_{(g,x)}:T_{(g,x)}(G\times \lev^{\circ})\longrightarrow T_{[g:x]}(G\times_{U_P}\p)$ is a vector space isomorphism for all $(g,x)\in G\times \lev^{\circ}$. It suffices to prove this claim when $g=1$, as $\iota_P$ is $G\times\{1\}$-equivariant. At such a point, the tangent spaces are
		\[T_{(1,x)}(G\times \lev^{\circ})=\g\times\lev\quad\text{and}\quad T_{[1:x]}(G\times_{U_P}\p)=(\g\times\p)/\un_P,\] where $\un_P$ is included in $\g\times\p$ as the subspace $\{(-y,[y,x]):y\in\un_P\}\subset\g\times\p$. With these identifications,
		$(\dd\iota_P)_{(1,x)}$ is the linear map
		\[(\dd\iota_P)_{(1,x)}:\g\times\lev\longrightarrow(\g\times\p)/\un_P,\quad (y,z)\mapsto [(y,z)].\] The identities $[\lev,\un_P]\subset\un_P$, $\lev\cap\un_P=\{0\}$, and $\g_x\cap\un_P=\{0\}$ imply that this map has a trivial kernel. Since $\dim(\g\times\lev)=\dim((\g\times\p)/\un_P)$, it follows that $(\dd\iota_P)_{(1,x)}$ is an isomorphism. By $G$-equivariance, the differential of $\iota_P$ is an isomorphism at every point of $G\times\lev^\circ$. Since $\iota_P$ is injective, it is a biholomorphism onto its image. This image is open in the classical topology of $G\times_{U_P}\p$. The image is also constructible and is therefore Zariski-open \cite[Expos\'e~XII, Corollaire~2.3]{SGA1}. The induced morphism onto this open subvariety is a bijective morphism of smooth irreducible complex varieties, hence an isomorphism \cite[Corollary~17.4.8]{TauvelYu}. This proves \textup{(i)}.
		
		We now prove \textup{(iii)}. Let $\omega$ and $\theta$ denote the symplectic forms on $G\times \lev^{\circ}$ and $G\times_{U_P}\p$, respectively. We must show that $\iota_P^*\theta=\omega$. Write $\Omega$ for the symplectic form on $G\times\g$ and $\pi:G\times\p\longrightarrow G\times_{U_P}\p$ for the geometric quotient morphism. Consider the inclusions $i:G\times \lev^{\circ}\longrightarrow G\times\g$, $j:G\times\p\longrightarrow G\times\g$, and $k:G\times \lev^{\circ}\longrightarrow G\times\p$. These inclusions give the commuting triangles
		\[\begin{tikzcd}
			& G\times\g\\
			G\times \lev^{\circ}\arrow[r,"k"]\arrow[ur,"i"]\arrow[dr,"\iota_P"] & G\times\p \arrow[d,swap,"\pi"] \arrow[u,"j"]\\
			& G\times_{U_P}\p
		\end{tikzcd}.\]
		Symplectic reduction gives $\pi^*\theta=j^*\Omega$. The two triangles then yield \[\iota_P^*\theta=k^*\pi^*\theta=k^*j^*\Omega=i^*\Omega=\omega.\]
	\end{proof}
	
	\subsection{The image of the open embedding}\label{subsec:embedding-image}
	To identify the image of $\iota_P$, we determine the $U_P$-orbits through points of $\lev^{\circ}$. Each $g\in U_P$ has the form $g=\exp(y)$ for some $y\in\un_P$. Since $\Ad_g=\exp(\ad_y)$ and $[\lev,\un_P]\subset\un_P$, we have $\Ad_g x\in x+\un_P$ for all $g\in U_P$ and $x\in\lev$. The following lemma identifies the $U_P$-orbit through $x$ with $x+\un_P$ when $x\in\lev^\circ$.
	
	\begin{lemma}\label{lem:orbit}
		The morphism
		\[\Ad\big\vert_{U_P\times \lev^{\circ}}:U_P\times \lev^{\circ}\longrightarrow\un_P+\lev^{\circ},\quad (g,x)\mapsto\Ad_g x\] is an isomorphism of varieties.
	\end{lemma}
	
	\begin{proof}
		As $U_P\times \lev^{\circ}$ and $\un_P+\lev^{\circ}$ are smooth irreducible complex varieties, it suffices to verify that our morphism is bijective \cite[Corollary~17.4.8]{TauvelYu}. We first verify injectivity. Let $(g,x),(h,y)\in U_P\times \lev^{\circ}$ be such that $\Ad_g x=\Ad_h y$. The projection $\p\longrightarrow\lev$ along $\un_P$ sends $\Ad_g x$ to $x$ and $\Ad_h y$ to $y$, implying that $x=y$. Hence $h^{-1}g\in U_P\cap G_x$. This stabilizer is connected because it is a closed subgroup of a complex unipotent group. Its Lie algebra satisfies $\un_P\cap\g_{x}\subset\un_P\cap\lev=\{0\}$. It follows that $U_P\cap G_x=\{1\}$ and $g=h$.
		
		To establish surjectivity, take $z\in\un_P+\lev^{\circ}$ and choose $x\in \lev^{\circ}$ with $z\in x+\un_P$. The orbit $U_Px\subset x+\un_P$ has the same dimension as $x+\un_P$, as $U_P\cap G_x=\{1\}$ gives $\dim(U_Px)=\dim(U_P)=\dim(x+\un_P)$. The orbit is closed because $U_P$ is unipotent and acts algebraically on the affine variety $\p$ \cite{Rosenlicht}. As $x+\un_P$ is irreducible, it follows that $U_Px=x+\un_P$. We conclude that $z=\Ad_g x$ for some $g\in U_P$.
	\end{proof}
	
	The projection $\p\longrightarrow\lev$ along $\un_P$ is $U_P$-invariant, and therefore induces a morphism $\pi_{\lev}:T^*(G/U_P)=G\times_{U_P}\p\longrightarrow\lev$. We have $\pi_{\lev}([g:x+z])=x$ for $g\in G$, $x\in\lev$, and $z\in\un_P$. Set
	\[
	T^*(G/U_P)^\circ\coloneqq\pi_{\lev}^{-1}(\lev^\circ).
	\]
	In this context, recall the open embedding $\iota_P:G\times\lev^\circ\longrightarrow G\times_{U_P}\p=T^*(G/U_P)$ from Section~\ref{subsec:open-embedding}.

	\begin{corollary}\label{cor:intrinsic-locus}
		Let $P\subset G$ be a parabolic subgroup with Levi factor $L$. Then the following hold.
		\begin{itemize}
			\item[\textup{(i)}] The image of $\iota_P$ is $T^*(G/U_P)^\circ$. This subset is $G\times L$-invariant, Zariski-open, and dense in $T^*(G/U_P)$.
			\item[\textup{(ii)}] The subset $T^*(G/U_P)^\circ$ is independent of the choice of Levi subalgebra of $\p$.
		\end{itemize}
	\end{corollary}
	\begin{proof}
		To prove \textup{(i)}, let $y\in\un_P+\lev^{\circ}$. Lemma~\ref{lem:orbit} gives a unique $(u,x)\in U_P\times\lev^{\circ}$ such that $y=\Ad_u x$. The equality $[g:y]=[gu:x]$ holds for all $g\in G$, implying that $\iota_P$ has image $\pi_{\lev}^{-1}(\lev^{\circ})=T^*(G/U_P)^\circ$. By Proposition~\ref{prop:chart}, $\iota_P$ is a $G\times L$-equivariant open embedding. Its image $T^*(G/U_P)^\circ$ is therefore $G\times L$-invariant and Zariski-open in $T^*(G/U_P)$. Since $T^*(G/U_P)$ is irreducible, the non-empty open subset $T^*(G/U_P)^\circ$ is dense.
		
		To prove \textup{(ii)}, fix another Levi subalgebra $\lev'$ of $\p$. Choose $u\in U_P$ such that $\lev'=\Ad_u\lev$. Since $U_P$ acts trivially on $\p/\un_P$, the projections satisfy $\pi_{\lev'}=\Ad_u\circ\pi_{\lev}$. Conjugation by $u$ carries $\g_x$ to $\g_{\Ad_u x}$ for each $x\in\lev$, and hence carries $\lev^{\circ}$ to $(\lev')^{\circ}$. It follows that $\pi_{\lev'}^{-1}((\lev')^{\circ})=\pi_{\lev}^{-1}(\lev^{\circ})$.
	\end{proof}
	
	\section{The morphism to an equivariant Slodowy slice}\label{sec:map}
	
	\begingroup
	Section~\ref{subsec:good-gradings} establishes an isomorphism of varieties that allows us to conjugate each element of a certain affine subspace of $\g$ into a Slodowy slice. In Section~\ref{subsec:symplectic-map}, we use this isomorphism to construct a $G$-equivariant symplectic morphism $\phi:G\times\lev^\circ\longrightarrow G\times(e+\g_f)$. We determine when $\phi$ is \'etale in terms of Richardson elements. In Section~\ref{subsec:proof-main}, we relate this criterion to good gradings and prove the Main Theorem. In Section~\ref{subsec:bielawski}, we use Bielawski's metric on the equivariant Slodowy slice to prove the hyperk\"ahler corollary of the introduction.
	\endgroup

	\subsection{\texorpdfstring{Homogeneous nilpotent elements and Slodowy slices}{Homogeneous nilpotent elements and Slodowy slices}}\label{subsec:good-gradings}

	Let $(e,h,f)\in\g^{\times 3}$ be an arbitrary $\slie_2$-triple. The affine subspace $e+\g_f\subset\g$ is called the \emph{Slodowy slice} associated to $(e,h,f)$. Recall from Section~\ref{subsec:lie-ingredients} that the left trivialization and Killing form give an identification $T^*G=G\times\g$. By \cite[Section~3.1]{GG}, the Slodowy slice $e+\g_f$ is a Poisson transversal in $\g$. It follows that $G\times(e+\g_f)$ is a symplectic subvariety of $T^*G$ \cite{Bielawski,CGL,CvP}. We call this symplectic subvariety the \emph{equivariant Slodowy slice} associated to $(e,h,f)$. Given a Levi subalgebra $\lev\subset\g$, we wish to conjugate each element of $e+\lev$ into $e+\g_f$. We do this when $\lev$ is the degree-zero component of a grading for which $(e,h,f)$ is homogeneous and $e$ has positive degree.

	A \emph{$\Z$-grading} of $\g$ is a direct sum decomposition
	\[
	\g = \bigoplus_{j \in \Z} \g(j)
	\]
	such that
	\begin{equation}\label{eq:grading-bracket}
		[\g(i), \g(j)] \subset \g(i + j)
	\end{equation}
	for all $i, j \in \Z$. Equation~\eqref{eq:grading-bracket} makes the linear map $D:\g\longrightarrow\g$ given by $D(x)\coloneqq jx$ for all $j\in\Z$ and $x\in\g(j)$ a derivation. Since $\g$ is semisimple, there is a unique $H\in\g$ such that $D=\ad_H$. We call $H$ the \emph{grading element}. The diagonalizability of $D$ implies that $H$ is semisimple. By construction, $\g(j)=\ker(\ad_H-j\,\mathrm{id}_{\g})$ for all $j\in\Z$. The subalgebra
	\[
	\g_{\ge 0} \coloneqq \bigoplus_{j\ge 0}\g(j)
	\]
	is parabolic with Levi factor $\g(0)=\g_H$ and nilpotent radical $\bigoplus_{j>0}\g(j)$ \cite[Sections~1--2]{EK}. We call the grading \emph{even} if $\g(j)=0$ for all odd $j\in\Z$.
	
	\begingroup
	Let $Q\subset G$ be a parabolic subgroup with Levi factor $L$. Write $\lev\subset\mathfrak q\subset\g$ for the Lie algebras of $L\subset Q\subset G$. Choose a Cartan subalgebra $\mathfrak h\subset\lev$ and a Borel subalgebra $\mathfrak b\subset\mathfrak q$ containing $\mathfrak h$. Let $\Delta$ be the resulting set of simple roots of $\g$ and $\Sigma\subset\Delta$ the subset of simple roots of $\lev$. The \emph{standard even grading} associated to $Q$ and $L$ is defined by the unique element $H\in\mathfrak h$ satisfying
	\[
	\alpha(H)=0\quad\text{for all }\alpha\in\Sigma\qquad\text{and}\qquad
	\alpha(H)=2\quad\text{for all }\alpha\in\Delta\setminus\Sigma.
	\]
	Since every root is an integral linear combination of simple roots, this grading is even. We have $\g(0)=\lev$, $\g_{\geq0}=\mathfrak q$, and $\bigoplus_{j>0}\g(j)=\un_Q$. The element $H$ lies in the center of $\lev$ and is independent of the choices of $\mathfrak h$ and $\mathfrak b$, as all such pairs are conjugate under $L$. We also refer to this grading as the standard even grading associated to $\mathfrak q$ and $\lev$.

	For the moment, let $\g=\bigoplus_{j\in\Z}\g(j)$ be an arbitrary $\Z$-grading. Fix a positive integer $d$ and a non-zero element $e\in\g(d)$. The graded Jacobson--Morozov theorem~\cite[Proposition~32.1.7]{TauvelYu} allows us to choose $h\in\g(0)$ and $f\in\g(-d)$ such that $(e,h,f)$ is an $\slie_2$-triple. We call such a triple \emph{homogeneous}. Write $\g_{\leq r}\coloneqq\bigoplus_{j\leq r}\g(j)$ for each $r\in\Z$ and set $A_{\leq r}\coloneqq A\cap\g_{\leq r}$ for any graded subspace $A$ of $\g$. For each $j\in\Z$, let $\operatorname{pr}_{\g(j)}:\g\longrightarrow\g(j)$ denote the projection associated to the grading. Given a morphism $a:X\longrightarrow\g$, we write $a_j\coloneqq\operatorname{pr}_{\g(j)}\circ a$ for all $j\in\Z$. The following proposition implies that for each $y\in\g_{\leq0}$, there is a unique $a\in [\g,f]_{\leq-d}$ for which $\Ad_{\exp(-a)}(e+y)\in e+(\g_f)_{\leq0}$.
	\begin{proposition}\label{lem:slodowy}
		The morphism
		\begin{equation}\label{e:perfect-slice}
			\alpha:[\g,f]_{\leq-d}\times\bigl(e+(\g_f)_{\leq0}\bigr)\longrightarrow e+\g_{\leq0},\qquad (a,s)\longmapsto\Ad_{\exp(a)}s
		\end{equation}
		is an isomorphism of varieties.
	\end{proposition}
	\begin{proof}
		For $a\in [\g,f]_{\leq-d}$, the endomorphism $\ad_a$ lowers degree by at least $d$. It follows that $\exp(\ad_a)(e+z)$ is polynomial in $(a,z)\in [\g,f]_{\leq-d}\times (\g_f)_{\leq0}$ and belongs to $e+\g_{\leq0}$. This gives the morphism in \eqref{e:perfect-slice}.

		Following the proof of \cite[Lemma~2.1]{GG}, we first consider the differential of $\alpha$ at $(0,e)$. Under the usual identifications of tangent spaces, this differential is
		\[
		[\g,f]_{\leq-d}\oplus (\g_f)_{\leq0}\longrightarrow\g_{\leq0},\qquad (a,z)\longmapsto[a,e]+z.
		\]
		Decomposing $\g$ into irreducible $\slie_2$-modules gives
		\[
		\g=[\g,e]\oplus\g_f\qquad\text{and}\qquad \g=[\g,f]\oplus\g_e.
		\]
		Each summand is graded, as $e$ and $f$ are homogeneous. The second decomposition implies that $a\mapsto[a,e]$ restricts to an isomorphism from $[\g,f]$ to $[\g,e]$. Since this isomorphism raises degree by $d$, it maps $[\g,f]_{\leq-d}$ isomorphically onto $[\g,e]_{\leq0}$. The first decomposition now gives
		\[
		\g_{\leq0}=[\g,e]_{\leq0}\oplus (\g_f)_{\leq0},
		\]
		implying that $(\dd\alpha)_{(0,e)}$ is an isomorphism.

		For $t\in\C^\times$, let $\delta_t$ be the Lie algebra automorphism of $\g$ given by $\delta_t(x)\coloneqq t^{-j}x$ for all $j\in\Z$ and $x\in\g(j)$. Consider the $\C^\times$-actions on the domain and codomain of $\alpha$, respectively, given by
		\[
		t\cdot(a,e+z)\coloneqq(\delta_t(a),e+t^d\delta_t(z))\qquad\text{and}\qquad
		t\cdot(e+y)\coloneqq e+t^d\delta_t(y)
		\]
		for all $t\in\C^\times$, $a\in[\g,f]_{\leq-d}$, $z\in(\g_f)_{\leq0}$, and $y\in\g_{\leq0}$. The identity $t^d\delta_t(e)=e$ gives
		\[
		\alpha(t\cdot(a,e+z))=\exp(\ad_{\delta_t(a)})\bigl(t^d\delta_t(e+z)\bigr)=t^d\delta_t(\alpha(a,e+z))
		\]
		for all such $t$, $a$, and $z$, proving equivariance. The weights on the degree-$j$ components of $a$ are $-j$ for all $j\leq-d$, while those on the degree-$j$ components of $z$ and $y$ are $d-j$ for all $j\leq0$. All these weights are positive.
		The actions therefore contract the domain and codomain of $\alpha$ to $(0,e)$ and $e$, respectively. Since $(\dd\alpha)_{(0,e)}$ is an isomorphism, the criterion used in the proof of \cite[Lemma~2.1]{GG} implies that $\alpha$ is an isomorphism.
	\end{proof}
	\endgroup

	\subsection{The symplectic map}\label{subsec:symplectic-map}
	Let $Q\subset G$ be a parabolic subgroup with Levi factor $L\subset Q$, and let $\overline Q\subset G$ be its opposite with respect to $L$. Denote their respective Lie algebras by $\mathfrak q\subset\g$ and $\overline{\mathfrak q}\subset\g$, their respective unipotent radicals by $U_Q\subset Q$ and $U_{\overline Q}\subset\overline Q$, and the respective Lie algebras of these radicals by $\un_Q\subset\mathfrak q$ and $\un_{\overline Q}\subset\overline{\mathfrak q}$. Write $\lev$ for the Lie algebra of $L$. Note that $\mathfrak q=\lev\oplus\un_Q$, $\overline{\mathfrak q}=\lev\oplus\un_{\overline Q}$, and $\g=\un_Q\oplus\lev\oplus\un_{\overline Q}$.

	\begingroup
	Recall from Section~\ref{subsec:morphism-intro} that we wish to act on each $(g,x)\in G\times\lev^\circ$ by an element of $G$ depending on $x$. We first determine when acting in this fashion defines a symplectic morphism from $G\times\lev^\circ$ to $T^*G$. Write $\theta^L$ for the left-invariant Maurer--Cartan form on $G$ and let $\operatorname{pr}_1$ and $\operatorname{pr}_2$ denote the projections of $G\times\lev^\circ$ onto its first and second factors, respectively.

	\begingroup
	As noted in Section~\ref{subsec:lie-ingredients}, $G\times\lev^\circ$ is a $G$-invariant symplectic subvariety of $T^*G$. The action of $G$ by left multiplication on the first factor is therefore Hamiltonian, with moment map $\mu_{\lev}$ given by the restriction of
	\[
	\mu:G\times\g\longrightarrow\g,\qquad (g,x)\longmapsto\Ad_g x.
	\]
	\endgroup
	\begin{proposition}\label{prop:closedness}
		Let $m:\lev^\circ\longrightarrow G$ be an algebraic morphism and consider the morphism
		\[
		\phi_m:G\times\lev^\circ\longrightarrow T^*G=G\times\g,\qquad (g,x)\longmapsto\bigl(gm(x)^{-1},\Ad_{m(x)}x\bigr).
		\]
		\begingroup
	Define $\beta_m\in\Omega^1(\lev^\circ)$ by
		\[
		(\beta_m)_x(v)\coloneqq\pair{x}{(m^*\theta^L)_x(v)}
		\]
		for all $x\in\lev^\circ$ and $v\in T_x\lev^\circ$.\endgroup{}
		Then the following hold.
		\begin{itemize}
			\item[\textup{(i)}] The morphism $\phi_m$ is $G$-equivariant with respect to left multiplication on the first factor of both its domain and codomain. Furthermore, $\mu\circ\phi_m=\mu|_{G\times\lev^\circ}=\mu_{\lev}$.
			\item[\textup{(ii)}] We have
			\[
			\phi_m^*\Omega=\Omega|_{G\times\lev^\circ}+\operatorname{pr}_2^*\dd\beta_m.
			\]
			In particular, $\phi_m$ is symplectic if and only if $\beta_m$ is closed.
		\end{itemize}
	\end{proposition}
	\begin{proof}
		Part~\textup{(i)} follows immediately from the definition of $\phi_m$.

		To prove \textup{(ii)}, we compute the pullback of the tautological one-form $\lambda$ in \eqref{eq:taut}. Write $M\coloneqq m\circ\operatorname{pr}_2$ and let $R:G\times\lev^\circ\longrightarrow G$ be the first component of $\phi_m$. Since $R=\operatorname{pr}_1 M^{-1}$, the product and inversion formulas for the Maurer--Cartan form give
		\[
		R^*\theta^L=\Ad_M\bigl(\operatorname{pr}_1^*\theta^L-M^*\theta^L\bigr).
		\]
		By the $\Ad$-invariance of the Killing form, we obtain
		\[
		\begin{aligned}
			\phi_m^*\lambda
			&=\pair{\Ad_M(\operatorname{pr}_2)}{R^*\theta^L}\\
			&=\pair{\operatorname{pr}_2}{\operatorname{pr}_1^*\theta^L}-\pair{\operatorname{pr}_2}{M^*\theta^L}\\
			&=\lambda|_{G\times\lev^\circ}-\operatorname{pr}_2^*\beta_m.
		\end{aligned}
		\]
		The identity in \textup{(ii)} now follows from the fact that $\Omega=-\dd\lambda$. Since $\lev^\circ\longrightarrow G\times\lev^\circ,\quad x\mapsto(1,x)$ is a section of $\operatorname{pr}_2$, the pullback $\operatorname{pr}_2^*$ is injective on differential forms. It follows that $\phi_m$ is symplectic if and only if $\dd\beta_m=0$.
	\end{proof}

	Let $\g=\bigoplus_{j\in\Z}\g(j)$ be the standard even grading associated to $Q$ and $L$. Fix a positive even integer $d$, a non-zero element $e\in\g(d)$, and a homogeneous $\slie_2$-triple $(e,h,f)$. Let $\alpha$ be as in Proposition~\ref{lem:slodowy}. In light of Proposition~\ref{prop:closedness}, it suffices to construct an algebraic morphism $m:\lev^\circ\longrightarrow G$ with the following two properties.
	\begin{itemize}
		\item[\textup{(i)}] We have $\Ad_{m(x)}x\in e+\g_f$ for all $x\in\lev^\circ$.
		\item[\textup{(ii)}] The one-form $\beta_m$ is closed.
	\end{itemize}
	\endgroup

	To obtain \textup{(i)}, we conjugate each $x\in\lev^\circ$ into $e+\g_f$ in two steps. Since $e\in\un_Q$, we have $e+x\in x+\un_Q$ for all $x\in\lev^\circ$. Applying Lemma~\ref{lem:orbit} to $Q$ gives a unique algebraic map $\ell:\lev^{\circ}\longrightarrow U_Q$ such that
	\begin{equation}\label{e:def-ell}
		\Ad_{\ell(x)}x=e+x\qquad\text{for all }x\in\lev^{\circ}.
	\end{equation}
	\begingroup
	Since $\lev=\g(0)$, the element $e+x$ belongs to $e+\g_{\leq0}$ for all $x\in\lev$. Proposition~\ref{lem:slodowy} therefore gives algebraic morphisms $a:\lev\longrightarrow [\g,f]_{\leq-d}$ and $z:\lev\longrightarrow (\g_f)_{\leq0}$ satisfying
	\[
	\alpha^{-1}(e+x)=(a(x),e+z(x))\qquad\text{for all }x\in\lev.
	\]
	The exponential map on $\un_{\overline Q}$ is an isomorphism of varieties onto $U_{\overline Q}$. As $[\g,f]_{\leq-d}\subset\un_{\overline Q}$, we obtain an algebraic morphism
	\begin{equation}\label{e:def-k}
		k:\lev\longrightarrow U_{\overline Q},\qquad x\longmapsto\exp(-a(x)).
	\end{equation}
	By \eqref{e:perfect-slice}, we have $\Ad_{k(x)}(e+x)=e+z(x)$ for all $x\in\lev$.
	Consider the morphism
	\[
	m:\lev^\circ\longrightarrow G,\qquad x\longmapsto k(x)\ell(x).
	\]
	Equation~\eqref{e:def-ell} gives $\Ad_{m(x)}x=\Ad_{k(x)}(e+x)=e+z(x)$ for all $x\in\lev^\circ$, proving \textup{(i)}. To establish \textup{(ii)}, we show that $\beta_m$ is exact.
	\begin{proposition}\label{prop:primitive}
		For $m=k\ell$ as above, we have
		\begin{equation}\label{eq:primitive}
			\beta_m=\frac12\dd\pair{h}{\cdot}.
		\end{equation}
	\end{proposition}
	\begin{proof}
		Fix $x\in\lev^\circ$ and $v\in T_x\lev^\circ$. The product rule for the Maurer--Cartan form and the $\Ad$-invariance of the Killing form give
		\[
		(\beta_m)_x(v)=\pair{\Ad_{\ell(x)}x}{(k^*\theta^L)_x(v)}+\pair{x}{(\ell^*\theta^L)_x(v)}.
		\]
		The Killing form pairs $\g(i)$ and $\g(j)$ trivially for all $i,j\in\Z$ with $i+j\ne0$, as the grading derivation is inner. The forms $\ell^*\theta^L$ and $k^*\theta^L$ take values in $\un_Q$ and $\g_{\leq-d}$, respectively. Both subspaces are orthogonal to $\lev$. It follows from \eqref{e:def-ell} that
		\[
		(\beta_m)_x(v)=\pair{e+x}{(k^*\theta^L)_x(v)}=\pair{e}{(k^*\theta^L)_x(v)}.
		\]

		Recall that $k=\exp(-a)$. The projection of $\g_{\leq-d}$ onto $\g(-d)$ annihilates $[\g_{\leq-d},\g_{\leq-d}]$, as this commutator lies in $\g_{\leq-2d}$. By the Baker--Campbell--Hausdorff formula, the map
		\[
		p:\exp(\g_{\leq-d})\longrightarrow\g(-d),\qquad \exp(b)\longmapsto b_{-d},
		\]
		is therefore a homomorphism to the additive group of $\g(-d)$, where $b_j$ denotes the degree-$j$ component of $b$ for all $b\in\g_{\leq-d}$ and $j\in\Z$. By naturality of the Maurer--Cartan form under group homomorphisms, we have
		\[
		(\dd p)_1\circ k^*\theta^L=\dd(p\circ k)=-\dd a_{-d}.
		\]
		The differential $(\dd p)_1$ is the projection onto $\g(-d)$. Since $e\in\g(d)$, we obtain
		\begin{equation}\label{eq:beta}
			\beta_m=-\dd\pair{e}{a_{-d}}.
		\end{equation}

		To evaluate the right-hand side of \eqref{eq:beta}, fix $x\in\lev$ and take the degree-zero component of the identity $\Ad_{\exp(a(x))}(e+z(x))=e+x$. This gives
		\[
		x=[a_{-d}(x),e]+z_0(x).
		\]
		Since $\g_f$ is graded, we have $[f,z_0(x)]=0$ and hence $\pair{h}{z_0(x)}=\pair{e}{[f,z_0(x)]}=0$. The invariance of the Killing form now gives
		\[
		\pair{h}{x}=\pair{h}{[a_{-d}(x),e]}=\pair{[e,h]}{a_{-d}(x)}=-2\pair{e}{a_{-d}(x)}.
		\]
		Substituting into \eqref{eq:beta} proves \eqref{eq:primitive}.
	\end{proof}

	\begin{corollary}\label{p:phi-symplectic}
		The morphism
		\begin{equation}\label{eq:slice-map}
			\phi:G\times\lev^\circ\longrightarrow G\times(e+\g_f),\qquad (g,x)\longmapsto\bigl(gm(x)^{-1},\Ad_{m(x)}x\bigr)
		\end{equation}
		is $G$-equivariant and symplectic. Furthermore, $\mu_{e+\g_f}\circ\phi=\mu_{\lev}$.
	\end{corollary}
	\begin{proof}
		By Proposition~\ref{prop:primitive}, $\beta_m$ is closed. The assertions follow from Proposition~\ref{prop:closedness}, as $\phi_m$ takes values in $G\times(e+\g_f)$ and the symplectic form on this slice is the restriction of $\Omega$.
	\end{proof}
	\endgroup

	We now determine when the morphism $\phi$ in \eqref{eq:slice-map} is \'etale. By Corollary~\ref{p:phi-symplectic}, the differential of $\phi$ is injective at every point of $G\times\lev^\circ$. Since $\dim\lev^\circ=\dim\lev$ and $\dim(e+\g_f)=\dim\g_f$, it follows that $\phi$ is \'etale if and only if
	\[
	\dim\lev=\dim\g_f.
	\]
	To determine when this equality holds, recall that $e\in\un_Q$ is a \emph{Richardson element for $Q$} if its $Q$-orbit is open and dense in $\un_Q$ \cite[Section~33.5]{TauvelYu}.

	\begin{proposition}\label{prop:richardson-dimension}
		Let $(e,h,f)\in\g^{\times 3}$ be an $\slie_2$-triple such that $e\in\un_Q$. Then
		\[
		\dim\lev=\dim\g_f
		\]
		if and only if $e$ is Richardson for $Q$.
	\end{proposition}
	\begin{proof}
		Since $e$ and $f$ are conjugate, we have
		\[
		\dim\g_f=\dim\g-\dim(Ge)=\dim\lev+2\dim\un_Q-\dim(Ge).
		\]
		Suppose that $e$ is Richardson for $Q$. We then have $\dim(Ge)=2\dim\un_Q$ \cite[Section~33.5]{TauvelYu}, implying that $\dim\lev=\dim\g_f$.

		To prove the converse, suppose that $\dim\lev=\dim\g_f$. It follows that $\dim(Ge)=2\dim\un_Q$. The decomposition $\g=\mathfrak q\oplus\un_{\overline Q}$ gives
		\[
		2\dim\un_Q=\dim[\g,e]\leq\dim[\mathfrak q,e]+\dim\un_{\overline Q}
		=\dim(Qe)+\dim\un_Q.
		\]
		We conclude that $\dim(Qe)=\dim\un_Q$, as $Qe\subset\un_Q$. The orbit $Qe$ is therefore open and dense in $\un_Q$.
	\end{proof}

	Let $e_Q$ be a Richardson element for $Q$. Since $\dim(Ge_Q)=2\dim\un_Q$, the preceding proof gives the following expression for the complex codimension of the holomorphic symplectic immersion $\phi$:
	\[
	\dim\g_f-\dim\lev=\dim(Ge_Q)-\dim(Ge).
	\]

	\subsection{Proof of the Main Theorem}\label{subsec:proof-main}
	We now prove the Main Theorem of Section~\ref{subsec:morphism-intro}. Let $P\subset G$ be a parabolic subgroup with Levi factor $L\subset P$ and unipotent radical $U_P$. Write $\lev\subset\p\subset\g$ for the Lie algebras of $L\subset P\subset G$. Consider an arbitrary $\slie_2$-triple $(e,h,f)\in\g^{\times 3}$ and its equivariant Slodowy slice $G\times(e+\g_f)$. Recall from Section~\ref{subsec:morphism-intro} that the cotangent lift of left translation on $G$ preserves $G\times\lev^\circ$ and $G\times(e+\g_f)$, where the left trivialization and Killing form are used to identify $T^*G$ with $G\times\g$. The corresponding moment maps~are
	\[
	\begin{aligned}
		\mu_{\lev}&:G\times\lev^\circ\longrightarrow\g, & (g,x)&\longmapsto\Ad_g x,\\
		\text{and}\qquad \mu_{e+\g_f}&:G\times(e+\g_f)\longrightarrow\g, & (g,s)&\longmapsto\Ad_g s.
	\end{aligned}
	\]
	Under the identification \eqref{eq:cotangent}, the restriction of the first component of \eqref{eq:cotangent-group-moment-map} to $G\times\p$ descends to the moment map
	\[
	\widetilde{\mu}_P:T^*(G/U_P)\longrightarrow\g,\qquad [g:y]\longmapsto\Ad_g y
	\]
	for the cotangent lift of left multiplication by $G$ on $G/U_P$. Write $\mu_P$ for the restriction of $\widetilde{\mu}_P$ to $T^*(G/U_P)^\circ$.
	
	\begingroup
	Let $Q\subset G$ be a parabolic subgroup with Levi factor $L$. Proposition~\ref{prop:richardson-dimension} leads us to ask when $\un_Q$ contains a Richardson element homogeneous for the standard even grading associated to $Q$ and $L$. To answer this question, we recall the following definition of Elashvili and Kac \cite{EK}.
	Let $\g=\bigoplus_{j\in\Z}\g(j)$ be a $\Z$-grading and let $e\in\g(2)$. We call the grading \emph{good for $e$} if
	\begin{equation}\label{eq:good}
		\ad_e:\g(j)\longrightarrow\g(j+2)\quad\text{is injective for all $j\leq-1$ and surjective for all $j\geq-1$.}
	\end{equation}
	We then call $e$ a \emph{good element} of the grading. In a grading that is good for $e$, the map $\ad_e:\g(-1)\longrightarrow\g(1)$ is bijective. The eigenspaces of $\ad_h$ give the \emph{Dynkin grading} of an $\slie_2$-triple $(e,h,f)$, which is good for $e$. We allow the good element to be zero, in which case the grading is the zero grading.
	We are interested in whether one can choose a parabolic subgroup $Q$ with Levi factor $L$ for which the standard even grading associated to $Q$ and $L$ is good.
	\endgroup
	\begin{definition}\label{def:good-parabolic}
		We call a parabolic subgroup $P\subset G$ \emph{good} if a Levi factor of its Lie algebra is the degree-zero component of an even good grading of $\g$.
	\end{definition}
	We are now in a position to state and prove the Main Theorem.
	\begingroup
	\begin{theorem}[Main Theorem]\label{thm:main}
		Let $P\subsetneq G$ be a parabolic subgroup with Levi factor $L$. Let $Q\subset G$ be a parabolic subgroup with Levi factor $L$, and write $\g=\bigoplus_{j\in\Z}\g(j)$ for the standard even grading associated to $Q$ and $L$. Fix a positive even integer $d$ and a non-zero element $e\in\g(d)$. Complete $e$ to a homogeneous $\slie_2$-triple $(e,h,f)$. Then the following hold.
		\begin{itemize}
			\item[\textup{(i)}] There is a $G$-equivariant algebraic symplectic morphism $\phi$ from $G\times\lev^\circ$ to the equivariant Slodowy slice $G\times(e+\g_f)$ satisfying $\mu_{e+\g_f}\circ\phi=\mu_{\lev}$. The composition
			\[
			\Phi_P\coloneqq\phi\circ\iota_P^{-1}:T^*(G/U_P)^\circ\longrightarrow G\times(e+\g_f)
			\]
			is a $G$-equivariant algebraic symplectic morphism satisfying $\mu_{e+\g_f}\circ\Phi_P=\mu_P$.
			\item[\textup{(ii)}] The morphism $\Phi_P$ is \'etale if and only if $e$ is Richardson for $Q$. This is equivalent to the equality $\dim\lev=\dim\g_f$. It is also equivalent to requiring that $d=2$ and that the standard even grading associated to $Q$ and $L$ be good for $e$.
			\item[\textup{(iii)}] The parabolic subgroup $P$ is good if and only if one can choose $Q$, $d$, and $e$ as above so that the morphism $\Phi_P$ constructed in \textup{(i)} is \'etale.
		\end{itemize}
	\end{theorem}
	\endgroup
	\begin{proof}
		To prove \textup{(i)}, apply the construction of Section~\ref{subsec:symplectic-map} to $Q$. By Corollary~\ref{p:phi-symplectic}, the algebraic morphism $\phi$ in \eqref{eq:slice-map} is $G$-equivariant and symplectic and satisfies $\mu_{e+\g_f}\circ\phi=\mu_{\lev}$. By Proposition~\ref{prop:chart} and Corollary~\ref{cor:intrinsic-locus}, $\iota_P$ is a $G$-equivariant symplectomorphism from $G\times\lev^\circ$ onto $T^*(G/U_P)^\circ$. It follows that $\Phi_P=\phi\circ\iota_P^{-1}$ is $G$-equivariant and symplectic. The remaining assertion follows from the identity $\mu_P\circ\iota_P=\mu_{\lev}$.

	\begingroup
		To prove \textup{(ii)}, observe that $\Phi_P$ is \'etale if and only if $\phi$ is \'etale, as $\iota_P$ is an isomorphism onto $T^*(G/U_P)^\circ$. The differential of $\phi$ is injective at every point by Corollary~\ref{p:phi-symplectic}. Since the domain and codomain of $\phi$ are smooth, $\phi$ is \'etale if and only if $\dim\lev=\dim\g_f$. By Proposition~\ref{prop:richardson-dimension}, this equality holds if and only if $e$ is Richardson for $Q$.

		Suppose that $e$ is Richardson for $Q$. Taking the tangent space to the open $Q$-orbit at $e$ gives
		\[
		\un_Q=[\mathfrak q,e]\mathrel{\subset}\bigoplus_{j\geq d}\g(j).
		\]
		Since $L\ne G$, at least one simple root has degree two in the standard even grading associated to $Q$ and $L$. It follows that $\g(2)\ne0$ and hence that $d\leq2$. Since $d$ is a positive even integer, we have $d=2$.
		 By \cite[Theorem~2.1]{EK}, an element $e\in\g(2)$ is Richardson for $Q$ if and only if the standard even grading associated to $Q$ and $L$ is good for $e$.

		To prove \textup{(iii)}, suppose first that the construction in \textup{(i)} gives an \'etale morphism for some choice of $Q$, $d$, and $e$. By \textup{(ii)}, the standard even grading associated to $Q$ and $L$ is good for $e$. Its degree-zero component is $\lev$, implying that $P$ is good.

		Conversely, suppose that $P$ is good. Conjugacy of the Levi factors of $P$ under $U_P$ gives an even good grading with degree-zero component $\lev$. Let $H$ be its grading element and choose a good element $e$. Choose a Cartan subalgebra of $\lev$ containing $H$ and a system of positive roots of $\g$ for which $H$ is dominant. Each simple root takes the value zero or two on $H$ by \cite[Theorem~1.2]{EK}, as the grading is even. Let $Q$ be the parabolic subgroup whose Lie algebra is the sum of the nonnegative graded pieces. Then $L$ is a Levi factor of $Q$, and $H$ defines the standard even grading associated to $Q$ and $L$. Since $P\ne G$, this grading is non-trivial. It follows from \eqref{eq:good} that $e\ne0$, as $\ad_e:\g(0)\longrightarrow\g(2)$ is surjective and $\g(2)\ne0$. Part~\textup{(ii)} now gives the desired \'etale morphism.
	\endgroup
	\end{proof}

	\subsection{Bielawski's metric and the hyperk\"ahler corollary}\label{subsec:bielawski}
	We use Bielawski's metric on the equivariant Slodowy slice $G\times(e+\g_f)$ to obtain a hyperk\"ahler structure on $T^*(G/U_P)^\circ$ when $\Phi_P$ is \'etale. A natural first step is to recall the essentials of hyperk\"ahler geometry.

	A \emph{hyperk\"ahler manifold} is a Riemannian manifold $(M,g_M)$ equipped with three orthogonal complex structures $I_1,I_2,I_3$ that are parallel for the Levi-Civita connection and satisfy $I_1I_2=I_3=-I_2I_1$. For $j=1,2,3$, write $\omega_j\coloneqq g_M(I_j\,\cdot,\cdot)$ for the K\"ahler form associated to $I_j$. The pair $(I_1,\omega_2+i\omega_3)$ gives $M$ a holomorphic symplectic structure. We call the hyperk\"ahler structure \emph{compatible} with a given holomorphic symplectic structure $(I,\Omega)$ on $M$ if $I_1=I$ and $\omega_2+i\omega_3=\Omega$.

	In their 1987 paper, Hitchin, Karlhede, Lindstr\"om, and Ro\v{c}ek develop the hyperk\"ahler quotient construction for tri-Hamiltonian actions \cite{HKLR}. Fix a maximal compact subgroup $K\subset G$ and write $\mathfrak k\coloneqq\operatorname{Lie}(K)$. Let $K$ act on a hyperk\"ahler manifold $(M,g_M,I_1,I_2,I_3)$ by isometries preserving each $I_j$. We call this action \emph{tri-Hamiltonian} if it admits three coadjoint-equivariant maps $\mu_j:M\longrightarrow\mathfrak k^*$ satisfying
	\[
		\dd\langle\mu_j,\xi\rangle=\iota_{\xi_M}\omega_j\qquad (\xi\in\mathfrak k,\ j=1,2,3),
	\]
	where $\langle\cdot,\cdot\rangle$ denotes the natural duality pairing and $\xi_M$ is the vector field generated by the one-parameter subgroup $\mathbb R\longrightarrow K$ given by $t\longmapsto\exp(t\xi)$. With respect to $I_1$, the \emph{complex moment map} is the holomorphic map $\mu_{\C}\coloneqq\mu_2+i\mu_3:M\longrightarrow\mathfrak k^*\otimes_{\mathbb R}\C\cong\g^*$. It satisfies $\dd\langle\mu_{\C},\xi\rangle=\iota_{\xi_M}(\omega_2+i\omega_3)$ for every $\xi\in\mathfrak k$.

	Let $\rho:\mathfrak{su}(2)\longrightarrow\mathfrak k$ be a real Lie algebra homomorphism with complexification $\rho_{\C}:\slie_2(\C)\longrightarrow\g$. Write $(e,h,f)\in\g^{\times 3}$ for the images of $E_{12}$, $[E_{12},E_{21}]$, and $E_{21}$ under $\rho_{\C}$. Every complex $\slie_2$-triple arises in this way for some maximal compact subgroup of $G$. Since maximal compact subgroups of $G$ are conjugate, every such triple has a $G$-conjugate arising from a homomorphism $\mathfrak{su}(2)\longrightarrow\mathfrak k$.
	
	\begin{theorem}[Bielawski]\label{thm:bielawski}
		Let $\rho:\mathfrak{su}(2)\longrightarrow\mathfrak k$ be a real Lie algebra homomorphism, and let $(e,h,f)\in\g^{\times 3}$ be the image of the standard triple under $\rho_{\C}$. The equivariant Slodowy slice $G\times(e+\g_f)$ admits a complete hyperk\"ahler metric with the following properties.
		\begin{itemize}
			\item[\textup{(i)}] Its first complex structure is the product complex structure, and its K\"ahler forms satisfy $\omega_2+i\omega_3=\Omega|_{G\times(e+\g_f)}$, where $\Omega$ is the canonical holomorphic symplectic form on $T^*G$.
			\item[\textup{(ii)}] The action of $K$ by left translation on the first factor is tri-Hamiltonian. Under the identification $\g^*\cong\g$ given by the Killing form, its complex moment map is $(g,s)\mapsto\Ad_g s$.
		\end{itemize}
	\end{theorem}
	
	Bielawski constructs the metric in \cite{Bielawski} and proves completeness in \cite[Theorem~1.1]{BielawskiOrbits}. Crooks and van Pruijssen describe the holomorphic symplectic form and moment map in the right trivialization of $T^*G$ \cite[Section~4.1 and Theorem~4.3]{CvP}. \begingroup
	To pass to the left trivialization, apply \cite[Theorem~4.3]{CvP} to the triple $(-e,h,-f)$. This triple is obtained by precomposing $\rho$ with conjugation by $\operatorname{diag}(i,-i)\in\mathrm{SU}_2$. The cotangent lift of inversion on $G$ restricts to a holomorphic symplectomorphism
	\[
	G\times(e+\g_f)\longrightarrow G\times(-e+\g_f),\qquad (g,s)\longmapsto(g^{-1},-s),
	\]
	where the domain and codomain are written in the left and right trivializations, respectively. This symplectomorphism intertwines left multiplication by $K$ with right multiplication by inverses on the first factor. It also pulls the complex moment map $(u,y)\mapsto-\Ad_{u^{-1}}y$ in \cite[Section~4.1]{CvP} back to $(g,s)\mapsto\Ad_g s$.\endgroup{} When $\rho=0$, Bielawski's metric is Kronheimer's metric on $T^*G$ \cite{Kronheimer}.
	
	Now let $(e,h,f)\in\g^{\times 3}$ be an arbitrary $\slie_2$-triple. Choose $a\in G$ such that Theorem~\ref{thm:bielawski} applies to the conjugated triple $(e',h',f')\coloneqq(\Ad_a e,\Ad_a h,\Ad_a f)$. The cotangent lift of right translation by $a^{-1}$ restricts to a $K$-equivariant holomorphic symplectomorphism
	\[
	G\times(e+\g_f)\longrightarrow G\times(e'+\g_{f'}),\qquad (g,s)\longmapsto(ga^{-1},\Ad_a s).
	\]
	Pulling back Bielawski's hyperk\"ahler structure along this symplectomorphism gives a hyperk\"ahler structure on $G\times(e+\g_f)$ compatible with the restriction of the canonical holomorphic symplectic form on $T^*G$ to $G\times(e+\g_f)$. By $K$-equivariance, the three moment maps pull back to moment maps for the action of $K$ by left multiplication on the first factor of $G\times(e+\g_f)$.
	
	\begin{corollary}\label{cor:levi-metric}
		Let $G$ be a connected complex semisimple group with Lie algebra $\g$. Suppose that $\g=\bigoplus_{j\in2\Z}\g(j)$ is an even good $\Z$-grading with degree-zero Levi subalgebra $\lev=\g(0)$. Then there is a compatible hyperk\"ahler structure on $G\times \lev^{\circ}$.
	\end{corollary}
	\begin{proof}
		If $\lev=\g$, then $G\times\lev^\circ=T^*G$ and the assertion follows from Kronheimer's construction \cite{Kronheimer}. Suppose that $\lev\ne\g$. Let $P$ be the parabolic subgroup with Lie algebra $\bigoplus_{j\geq0}\g(j)$ and let $L$ be its Levi factor with Lie algebra $\lev$. By Definition~\ref{def:good-parabolic}, $P$ is good. By Theorem~\ref{thm:main}\textup{(iii)}, we may choose $Q$, $d$, and $e$ so that $\Phi_P$ is \'etale. Complete $e$ to an $\slie_2$-triple $(e,h,f)$ homogeneous for the standard even grading associated to $Q$ and $L$. The morphism $\phi=\Phi_P\circ\iota_P$ is therefore \'etale. It follows that each point of $G\times\lev^\circ$ has an open neighborhood in the classical topology that $\phi$ maps biholomorphically onto an open subset of $G\times(e+\g_f)$. Pulling back Bielawski's metric and complex structures along $\phi$ gives a hyperk\"ahler structure on $G\times \lev^{\circ}$. The first complex structure is the given one, as $\phi$ is holomorphic. Corollary~\ref{p:phi-symplectic} gives $\omega_2+i\omega_3=\Omega|_{G\times \lev^{\circ}}$ for the resulting K\"ahler forms. This proves compatibility. Since $\phi$ is $G$-equivariant, the three moment maps on $G\times(e+\g_f)$ pull back to moment maps for left translation by $K$ on $G\times\lev^{\circ}$.
	\end{proof}
	
	\begin{corollary}\label{cor:cotangent-metric}
		Let $P\subsetneq G$ be a good parabolic subgroup with Levi factor $L\subset P$, and fix a maximal compact subgroup $K\subset G$. Then the following hold.
		\begin{itemize}
			\item[\textup{(i)}] The $G\times L$-invariant, Zariski-open, dense subset $T^*(G/U_P)^\circ$ admits a hyperk\"ahler structure whose first complex structure is the given one and whose associated holomorphic symplectic form is the restriction of the canonical holomorphic symplectic form on $T^*(G/U_P)$.
			\item[\textup{(ii)}] The cotangent lift of left multiplication by $K$ on the parabolic base affine space $G/U_P$ restricts to a tri-Hamiltonian action on $T^*(G/U_P)^\circ$ for this structure.
		\end{itemize}
	\end{corollary}
	\begin{proof}
		To prove \textup{(i)}, choose $Q$, $d$, $e$, and a homogeneous $\slie_2$-triple $(e,h,f)$ as in Theorem~\ref{thm:main}\textup{(iii)} so that $\Phi_P$ is \'etale. Pulling back Bielawski's hyperk\"ahler structure along $\Phi_P$ therefore gives a hyperk\"ahler structure on $T^*(G/U_P)^\circ$. Its first complex structure is the given one because $\Phi_P$ is holomorphic. The holomorphic symplectic form on $G\times(e+\g_f)$ pulls back along $\Phi_P$ to the restriction of the canonical holomorphic symplectic form on $T^*(G/U_P)$.

		For \textup{(ii)}, the $K$-equivariance of $\Phi_P$ ensures that the three moment maps for left translation by $K$ on $G\times(e+\g_f)$ pull back to moment maps for the cotangent lift on $T^*(G/U_P)^\circ$.
	\end{proof}

	\section{Classification of good standard parabolics}\label{sec:classification}

	In Section~\ref{subsec:nice-parabolics}, we give a criterion for a standard parabolic subgroup to be good in terms of the nice parabolic subalgebras of Baur and Wallach. In Section~\ref{subsec:classical-parabolics}, we express this criterion in terms of Levi block lengths for the classical types. We also record the limiting proportion of good standard parabolic subgroups in each classical family. In Section~\ref{subsec:exceptional-parabolics}, we apply the criterion of Section~\ref{subsec:nice-parabolics} to the exceptional types. We sketch the proofs of Proposition~\ref{prop:proportions} and Theorem~\ref{thm:exceptional}.

	\subsection{Levi factors and nice parabolics}\label{subsec:nice-parabolics}
	Recall from Definition~\ref{def:good-parabolic} that a parabolic subgroup $P\subset G$ is good if a Levi factor of its Lie algebra $\p$ is the degree-zero component of an even good grading of $\g$. Since the adjoint action of $G$ takes even good gradings to even good gradings, goodness is invariant under conjugation by elements of $G$. It therefore suffices to classify the good standard parabolic subgroups of $G$.
    
    Since the Levi factors of $P$ are conjugate under $U_P$ and conjugation preserves even good gradings, goodness depends only on the $G$-conjugacy class of a Levi factor. For $P\ne G$, the Main Theorem characterizes goodness in terms of the existence of an \'etale morphism in our construction. We include $P=G$ in the classification, as the zero grading is even and good for $0$. 

	Fix a Cartan subalgebra $\mathfrak h\subset\g$ and a set $\Delta\subset\mathfrak h^*$ of simple roots. For $\Sigma\subset\Delta$, write $P_\Sigma$ for the standard parabolic subgroup whose Levi root subsystem is generated by $\Sigma$. We call a subset $\Sigma\mathrel{\subset}\Delta$ \emph{good} if $P_\Sigma$ is good. Let $\p_\Sigma$ denote the Lie algebra of $P_\Sigma$ and $\lev_\Sigma$ its standard Levi subalgebra. To give a root-theoretic criterion for $P_\Sigma$ to be good, let $R$ and $W$ be the root system and Weyl group of $(\g,\mathfrak h)$. For $T\subset\Delta$, put $R_T\coloneqq R\cap\Z T$. Then $\lev_T=\mathfrak h\oplus\bigoplus_{\beta\in R_T}\g_\beta$. Define $H_T\in\mathfrak h$ by $\alpha(H_T)=0$ for $\alpha\in T$ and $\alpha(H_T)=2$ for $\alpha\in\Delta\setminus T$. The element $H_T$ defines the standard even grading associated to $\p_T$ and $\lev_T$. In particular, the zero eigenspace of $\ad_{H_T}$ is $\lev_T$, and the sum of its nonnegative eigenspaces is $\p_T$.

	\begingroup
	Let $Q\subset G$ be a parabolic subgroup with Lie algebra $\mathfrak q$ and let $\lev$ be a Levi factor of $\mathfrak q$. We call $\mathfrak q$ \emph{good} if $Q$ is good. A Richardson element for $Q$ is also called a Richardson element for $\mathfrak q$. Following Baur and Wallach \cite{BW}, we call $\mathfrak q$ \emph{nice} if the degree-two component of the standard even grading associated to $\mathfrak q$ and $\lev$ contains a Richardson element for $\mathfrak q$. This condition is independent of the choice of $\lev$, as the Levi factors of $\mathfrak q$ are conjugate under the unipotent radical of the corresponding parabolic subgroup. For each $j\in\Z$, the degree-$2j$ component of the standard even grading is the degree-$j$ component of the grading used by Baur and Wallach. In particular, $\p_T$ is nice if and only if the $2$-eigenspace of $\ad_{H_T}$ contains a Richardson element for $\p_T$. For parabolic subalgebras of $\mathfrak{gl}_N$, Brundan and Kleshchev use the term \emph{good} for what we call \emph{nice} \cite[Section~7]{BK}.

	Let $L$ be a Levi factor of $P$. If $P\ne G$, parts~\textup{(ii)} and~\textup{(iii)} of Theorem~\ref{thm:main} imply that $P$ is good if and only if $L$ is a Levi factor of some parabolic subgroup $Q\subset G$ with nice Lie algebra. The same equivalence holds for $P=G$, as $0$ is Richardson for $\g$. The following proposition expresses this criterion in terms of the Weyl group.
	\endgroup
	\begin{proposition}\label{prop:nice}
		The standard parabolic $P_\Sigma$ is good if and only if there exist $T\subset\Delta$ and $w\in W$ such that $\p_T$ is nice and $w(R_T)=R_\Sigma$.
	\end{proposition}
	\begin{proof}
		If $\Sigma=\Delta$, it suffices to take $T=\Delta$ and $w=1$. We may therefore assume that $\Sigma\ne\Delta$.

		Suppose that $\lev_\Sigma$ is the degree-zero part of an even good grading with good element $e$. Its grading derivation is $\ad_H$ for some $H$ in the center of $\lev_\Sigma$ and hence in $\mathfrak h$. Choose $w\in W$ such that $w^{-1}H$ is dominant. Choose a representative $n$ of $w^{-1}$ in the normalizer of $\mathfrak h$ in $G$, and set $e'\coloneqq\Ad_n e$. The grading defined by $w^{-1}H$ is good for $e'$. By \cite[Theorem~1.2]{EK}, each simple root takes the value zero, one, or two on $w^{-1}H$. Since the grading is even, only zero and two can occur. Taking $T\coloneqq\{\alpha\in\Delta:\alpha(w^{-1}H)=0\}$ gives $w^{-1}H=H_T$ and $w(R_T)=R_\Sigma$.
		 It follows that $e'$ belongs to the $2$-eigenspace of $\ad_{H_T}$. By \cite[Theorem~2.1]{EK}, $e'$ is Richardson for $\p_T$, proving that $\p_T$ is nice.

		To prove the converse, suppose that $\p_T$ is nice and $w(R_T)=R_\Sigma$. Choose a Richardson element $e$ for $\p_T$ in the $2$-eigenspace of $\ad_{H_T}$. The standard even grading defined by $H_T$ is good for $e$ \cite[Theorem~2.1]{EK}. The degree-zero part of this grading is $\lev_T$. A representative of $w$ in the normalizer of $\mathfrak h$ carries the grading to an even good grading with degree-zero part $\lev_\Sigma$. This proves that $P_\Sigma$ is good.
	\end{proof}
The derivation defining any $\Z$-grading of $\g$ preserves each simple ideal of $\g$. In light of \eqref{eq:good}, we may therefore assume that $\g$ is simple. Proposition~\ref{prop:nice} allows us to classify the good standard parabolic subgroups of $G$ by combining the classification of nice parabolic subalgebras due to Baur and Wallach \cite{BW,BWe} with the action of the Weyl group on the Levi root subsystems of $\g$. 
    
	\subsection{Classical types}\label{subsec:classical-parabolics}
Following Baur and Wallach \cite{BW}, we realize the Lie algebras of types $A_n$, $B_n$, $C_n$, and $D_n$ as subalgebras of $\mathfrak{gl}_N$ for $N=n+1$, $2n+1$, $2n$, and $2n$, respectively. We take $\mathfrak h$ to be diagonal and choose $\Delta$ with respect to the upper-triangular Borel. In type $A_n$, $\g$ consists of traceless $(n+1)\times (n+1)$ matrices, and the standard parabolic subalgebras consist of traceless block upper-triangular matrices. Each such parabolic subalgebra is labeled by its list of block lengths $(d_1,\ldots,d_r)$, where $d_j>0$ for all $1\leq j\leq r$, $r\ge 1$ is the number of blocks, and $d_1+\cdots+d_r=N$. The corresponding standard Levi subalgebra consists of block-diagonal matrices with block lengths $(d_1,\ldots,d_r)$, and is isomorphic to the subspace of matrices in $\mathfrak{gl}_{d_1}\oplus \cdots \oplus \mathfrak{gl}_{d_r}$ with total trace equal to $0$.
 
The orthogonal types $B_n$ and $D_n$ are realized as matrices infinitesimally preserving the symmetric bilinear form given by the matrix with $(i,N+1-i)$ entry equal to $1$ (i.e. the skew diagonal) and all other entries equal to $0$. In type $C_n$, the corresponding bilinear form is skew-symmetric. The $(i,N+1-i)$ entry of its matrix is $1$ for $i\le N/2$ and $-1$ for $i>N/2$, with all other entries equal to $0$. The intersection of $\g$ with upper-triangular matrices is a Borel subalgebra of $\g$, and the standard parabolic subalgebras are the parabolic subalgebras containing this Borel. In types $B_n$ and $C_n$, the standard parabolic subalgebras are obtained by intersecting $\g$ with a standard parabolic subalgebra of $\mathfrak{gl}_N$ whose list of block lengths is \emph{palindromic}:
\begin{equation}
\label{e:palindrome}
(d_1,\ldots,d_r,c,d_r,\ldots,d_1),
\end{equation}
where $r\geq0$ and $2\sum_{i=1}^r d_i+c=N$. We omit the middle block when $c=0$. The corresponding standard Levi subalgebra is isomorphic to $\mathfrak{gl}_{d_1}\oplus \cdots \oplus\mathfrak{gl}_{d_r}\oplus \g_c$, where we omit the last summand when $c=0$ and otherwise take $\g_c$ to be either $\mathfrak{so}_c$ (if $\g$ is type $B_n$) or $\mathfrak{sp}_c$ (if $\g$ is type $C_n$).

The standard parabolics of type $D_n$ admit a description similar to that in types $B_n$ and $C_n$ in terms of block upper-triangular matrices with a palindromic list of block lengths \eqref{e:palindrome}, with two additional caveats:
\begin{enumerate}
    \item palindromes $(d_1,\ldots,d_r,2,d_r,\ldots,d_1)$ and $(d_1,\ldots,d_r,1,1,d_r,\ldots,d_1)$ yield the same parabolic subalgebra;
    \item palindromes having $c=0$ and $d_r>1$ yield two standard parabolics instead of one: the block upper-triangular one, and a second one obtained by conjugating the block upper-triangular one by the permutation matrix that swaps the standard basis vectors $e_n,e_{n+1}$ of $\mathbb{C}^{2n}$.
\end{enumerate}
The corresponding standard Levi subalgebra is again isomorphic to $\mathfrak{gl}_{d_1}\oplus \cdots \oplus\mathfrak{gl}_{d_r}\oplus \mathfrak{so}_c$, just as for type $B_n$. We omit the last summand when $c=0$. To explain caveat (1), observe that $\mathfrak{so}_2\simeq \mathfrak{gl}_1$ consists of diagonal matrices with diagonal entries $a,-a$, where $a \in \mathbb{C}$. This also explains why the description of the corresponding Levi subalgebra is correct for either choice of palindrome: $(d_1,\ldots,d_r,2,d_r,\ldots,d_1)$ or $(d_1,\ldots,d_r,1,1,d_r,\ldots,d_1)$.
\begin{example}
    Consider $\mathfrak{so}_8$. There are $4$ simple roots and hence $2^4=16$ standard parabolic subalgebras. There are $12$ palindromic lists of block lengths summing to $8$ and not containing middle entries $1,1$:
    \begin{align*}
        (8), &(4,4), (1,6,1), (2,4,2),(3,2,3),(2,2,2,2),(1,3,3,1), (1,1,4,1,1),\\
        &(1,2,2,2,1),(2,1,2,1,2),(1,1,2,2,1,1),(1,1,1,2,1,1,1).
    \end{align*}
    Of these the $4$ lists $(4,4)$, $(2,2,2,2)$, $(1,3,3,1)$, and $(1,1,2,2,1,1)$ have $c=0$ and so yield a second standard parabolic after conjugating by the permutation $e_4\leftrightarrow e_5$. This yields a total of $12+4=16$ standard parabolic subalgebras.
\end{example}
Regarding caveat (2), note that the permutation matrix for $e_n\leftrightarrow e_{n+1}$ does not belong to $\mathrm{SO}_{2n}(\mathbb{C})$, but conjugation by this matrix still gives an outer automorphism of $\g$. This automorphism also preserves niceness, as it carries the standard even grading and the Richardson orbit to the corresponding grading and orbit. Since \emph{any} automorphism of $\g$ takes even good gradings to even good gradings, from the point of view of the classification of good parabolics, caveat (2) does not cause any difficulty, since the two standard parabolic subalgebras indexed by a palindrome $(d_1,\ldots,d_r,d_r,\ldots,d_1)$ with $d_r>1$ are either both good or both not good.

Weyl conjugacy of the block-diagonal standard Levi subalgebras in all four classical types $A_n$, $B_n$, $C_n$, and $D_n$ is easy to describe. In type $A_n$, the block-diagonal Levi subalgebras have a list of block lengths $(d_1,\ldots,d_r)$, and the Weyl group allows us to permute $d_1,\ldots,d_r$. Up to Weyl conjugacy, it follows that such a block-diagonal Levi subalgebra is described by a multi-set $\mathcal{D}=\{d_1,\ldots,d_r\}$. In types $B_n$, $C_n$, and $D_n$, the block-diagonal standard Levi subalgebras have a palindromic list of block lengths $(d_1,\ldots,d_r,c,d_r,\ldots,d_1)$, and the Weyl group allows us to permute $d_1,\ldots,d_r$ together with their reflected blocks, so that up to Weyl conjugacy such a block-diagonal Levi subalgebra is described by a pair $(\mathcal{D};c)$, where $\mathcal{D}=\{d_1,\ldots,d_r\}$ is a multi-set. In the case of type $D_n$, one must bear in mind, from caveat (1) above, that the block length data $(\mathcal{D}\sqcup \{1\};0)$ and $(\mathcal{D};2)$ describe the same Weyl conjugacy class of block-diagonal Levi subalgebras. For instance, with $\g=\mathfrak{so}_8$, the Levi with list of block lengths $(1,3,3,1)$ is related by the action of an element of the Weyl group to that with list $(3,2,3)$. With the above description of the Weyl conjugacy classes of standard block-diagonal Levi subalgebras, it becomes a combinatorial exercise to determine which block length data ($\mathcal{D}$ in type A, or $(\mathcal{D};c)$ in types B, C or D) arise from standard Levi subalgebras Weyl-conjugate to those appearing in Baur and Wallach's classification \cite{BW} of nice parabolic subalgebras. For the statement below we use the convention that $\max \emptyset=0$.

\begin{theorem}\label{thm:classical}
    Suppose that $\g\subset \mathfrak{gl}_N$ is simple of classical type and let $\mathfrak{p}\subset \g$ be a block upper-triangular standard parabolic subalgebra. Let $\mathcal{D}$ (in type A) or $(\mathcal{D};c)$ (in types B, C or D) be the block length datum of its standard block-diagonal Levi subalgebra. The following criteria determine whether $\mathfrak{p}$ is good.
    \begin{itemize}
        \item[\textup{(i)}] In type $A_n$, every $\mathfrak{p}$ is good.
        \item[\textup{(ii)}] In type $B_n$, $\mathfrak{p}$ is good if and only if either $\max \mathcal{D}\leq c$, or $\max\mathcal{D}=c+1$ and this value occurs exactly once in the multi-set $\mathcal{D}$.
        \item[\textup{(iii)}] In type $C_n$, $\mathfrak{p}$ is good if and only if either $c=0$, or $\max\mathcal{D}\leq c$ and each odd value occurs at most once in the multi-set $\mathcal{D}$.
        \item[\textup{(iv)}] Recall that for type $D_n$, Weyl conjugacy classes of block-diagonal standard Levi subalgebras may have either one or two block length data $(\mathcal{D};c)$. In type $D_n$, $\mathfrak{p}$ is good if and only if at least one of those block length data satisfies one of the following conditions.
        \begin{itemize}
            \item[\textup{(a)}] $c=0$ and each odd value occurs at most once in the multi-set $\mathcal{D}$.
            \item[\textup{(b)}] $c>0$ and $\max\mathcal{D}\leq c$.
            \item[\textup{(c)}] $c>0$, $\max\mathcal{D}=c+1$, and this value occurs exactly once in the multi-set $\mathcal{D}$.
        \end{itemize}
    \end{itemize}
    In types A, B, and C, all standard parabolic subalgebras are block upper-triangular. In type D there are additional standard parabolic subalgebras $\mathfrak{p}'$ that are obtained by conjugating a block upper-triangular standard parabolic subalgebra $\mathfrak{p}$ by the permutation matrix that swaps the standard basis vectors $e_n,e_{n+1}$ of $\mathbb{C}^{2n}$; in this case $\mathfrak{p}'$ is good if and only if $\mathfrak{p}$ is good.
\end{theorem}
\begin{proof}
Let $\lev$ be the standard block-diagonal Levi subalgebra of the standard block upper-triangular parabolic $\mathfrak{p}$. By Proposition~\ref{prop:nice}, $\mathfrak{p}$ is good if and only if there exists a nice standard parabolic subalgebra whose Levi subalgebra is conjugate to $\lev$ by an element of the Weyl group. Weyl conjugacy classes of standard Levi subalgebras are described by the block length datum ($\mathcal{D}$ in type A or $(\mathcal{D};c)$ in types B, C, and D), except that in type D with $c=0$ and all elements of $\mathcal{D}$ even, the datum determines two classes interchanged by the automorphism in caveat (2) \cite[Section~4.5 and Lemma~4.6(b),(c)]{Hesselink}. In type $D_n$, Hesselink's convention amounts to using $(\mathcal{D}\sqcup\{1\};0)$ in place of $(\mathcal{D};2)$. Two $G$-conjugate standard Levi subalgebras are Weyl-conjugate, since one may multiply a conjugating element on the left by an element of the second Levi subgroup so as to normalize $\mathfrak h$. The criteria of Baur and Wallach \cite{BW,BWe} for a standard parabolic subalgebra to be nice concern the ordered sequence of block lengths of the parabolic subalgebra. Thus the proof reduces to determining for which block length data ($\mathcal{D}$ in type A, or $(\mathcal{D};c)$ in types B, C and D) the multi-set $\mathcal{D}$ admits an ordering $(d_1,\ldots,d_r)$ such that the corresponding list of block lengths ($(d_1,\ldots,d_r)$ in type A, or $(d_1,\ldots,d_r,c,d_r,\ldots,d_1)$ in types B, C and D) satisfies the Baur--Wallach criterion. Recall that a sequence is \emph{unimodal} if it is weakly increasing up to some term and weakly decreasing thereafter. If $\mathcal{D}=\emptyset$, then $\mathfrak{p}=\g$ is nice, so we may assume for the remainder of the proof that $\mathcal{D}\ne \emptyset$. In the proof for types B, C, and D, we sometimes write the list of block lengths as $(d_1,\ldots,d_r,c,d_r,\ldots,d_1)$, but it should be understood that when $c=0$, $c$ should be omitted from the list.

In type $A_n$, \cite[Theorem 1.1]{BW} states that a block upper-triangular parabolic is nice if and only if its list of block lengths is unimodal. Putting the multi-set $\mathcal{D}=\{d_1,\ldots,d_r\}$ in weakly increasing order, we obtain \textup{(i)}.

For types $B_n$, $C_n$, and $D_n$, we start by observing when it is possible to order the elements of $\mathcal{D}=\{d_1,\ldots,d_r\}$ so as to obtain a unimodal list of block lengths. Let $a_1,\ldots,a_r$ be an ordering of the elements of $\mathcal{D}$. If $c>0$, then $(a_1,\ldots,a_r,c,a_r,\ldots,a_1)$ is unimodal if and only if $a_1\leq\cdots\leq a_r\leq c$. It follows that a unimodal ordering exists if and only if $\max \mathcal{D}\leq c$. If $c=0$, then any ordering of the elements of $\mathcal{D}$ satisfying $a_1\leq\cdots\leq a_r$ gives rise to a unimodal block sequence $(a_1,\ldots,a_r,a_r,\ldots,a_1)$.

In type $B_n$, \cite[Theorem~1.2]{BW} states that a block upper-triangular parabolic is nice if and only if either the list of block lengths $(b_1,\ldots,b_r,c,b_r,\ldots,b_1)$ is unimodal or it takes the form
\begin{equation}
\label{e:typeB-nonunimodal}
    (b_1,\ldots,b_t,\underbrace{b_t-1,\ldots,b_t-1}_{s\text{ terms}},b_t,\ldots,b_1),
\end{equation}
where $s,t\geq 1$, $b_1\leq\cdots\leq b_t$, and $b_{t-1}<b_t$ if $t>1$. The discussion in the previous paragraph implies that $\mathfrak{p}$ is good whenever $\max \mathcal{D}\leq c$. It remains to consider the non-unimodal case, so suppose that $\mathfrak{p}$ is good with datum $(\mathcal{D};c)$, and that after choosing an ordering of $\mathcal{D}$, one obtains a list of block lengths as in \eqref{e:typeB-nonunimodal}. Since the list of block lengths has an odd number of elements, $s$ is odd and $c=b_t-1$. It follows that $\mathcal{D}$ consists of $b_1,\ldots,b_t$ and $(s-1)/2$ additional copies of $c$. In particular, $\max \mathcal{D}=b_t=c+1$. The strict inequality $b_{t-1}<b_t$ for $t>1$ ensures that $c+1$ occurs precisely once in $\mathcal{D}$. This proves that if $\mathfrak{p}$ is good, then one of the two conditions on $\mathcal{D}$ and $c$ in \textup{(ii)} holds. Conversely, suppose that $\max \mathcal{D}=c+1$ and that $c+1$ occurs precisely once in $\mathcal{D}$. Choose an ordering $a_1,\ldots,a_r$ of the elements of $\mathcal{D}$ satisfying $a_1\leq\cdots\leq a_r$. We then have $a_r=c+1$ and $a_{r-1}<a_r$ if $r>1$. The block sequence
    \[
    (a_1,\ldots,a_r,c,a_r,\ldots,a_1)
    \]
therefore takes the form~\eqref{e:typeB-nonunimodal} with $t=r$, $s=1$, and $b_i=a_i$ for all $1\leq i\leq r$. It follows that this sequence defines a nice parabolic subalgebra. Since $(a_1,\ldots,a_r)$ was obtained by ordering the elements of $\mathcal{D}$, it follows that $\mathfrak{p}$ is good. This completes the proof of \textup{(ii)}.

In type $C_n$, \cite[Theorem~1.3]{BW} states that a block upper-triangular parabolic is nice if and only if the list of block lengths $(b_1,\ldots,b_r,c,b_r,\ldots,b_1)$ is unimodal and, when the number of blocks is odd, each odd block length occurs exactly twice. If $c=0$, then the number of blocks is even, and choosing a weakly increasing ordering of $\mathcal{D}$ yields a unimodal list of block lengths. On the other hand, if $c>0$, then $\max \mathcal{D}\leq c$ is necessary and sufficient in order to have an ordering of $\mathcal{D}$ such that the resulting sequence is unimodal. If $c>0$, then the number of blocks is odd, and the additional requirement that each odd block length occurs exactly twice comes into force. Since $c$ is necessarily even, each odd block length occurs exactly twice if and only if each odd value occurs at most once in the multi-set $\mathcal{D}$. This proves \textup{(iii)}.

In type $D_n$ (with $n\ge 3$), some parabolic subalgebras have two valid lists of block lengths, in which case Baur and Wallach choose the list with $c=2$ by default. Their classification result \cite[Theorem~1.4]{BW} (with the correction in \cite{BWe}) states that a block upper-triangular parabolic is nice if and only if the list of block lengths $(a_1,\ldots,a_r,c,a_r,\ldots,a_1)$ (using the default choice when applicable) satisfies at least one of the following three conditions:
\begin{itemize}
    \item[\textup{(A)}] It is unimodal with an even number of blocks, and each odd block length occurs exactly twice.
    \item[\textup{(B)}] It is unimodal with an odd number of blocks.
    \item[\textup{(C)}] The list of block lengths is of the form \eqref{e:typeB-nonunimodal}:
\begin{equation}
\label{e:typeD-nonunimodal}
    (b_1,\ldots,b_t,\underbrace{b_t-1,\ldots,b_t-1}_{s\text{ terms}},b_t,\ldots,b_1),
\end{equation}
    where $s,t\geq1$, $b_t$ is odd, $b_1\leq\cdots\leq b_t$, $b_{t-1} < b_t$ when $t>1$, and each odd block length occurs exactly twice if $s$ is even.
\end{itemize}
Suppose that (a) holds. Since $c=0$, the number of blocks is even. If we order $\mathcal{D}$ to be weakly increasing, then the corresponding list of block lengths is unimodal, with each odd block length occurring exactly twice, and hence satisfies (A) (note that if the resulting unimodal sequence had a middle $1,1$ contrary to the Baur--Wallach default choice, the weakly increasing ordering and (a) would imply that $(1,1)$ is the entire sequence of block lengths, hence $n=1$, contradicting $n\ge 3$), and this proves that $\mathfrak{p}$ is good. Similarly, if (b) holds, then, since $c>0$, the number of blocks is odd. The condition $\max \mathcal{D}\le c$ implies that when $\mathcal{D}$ is ordered to be weakly increasing, the corresponding list of block lengths is unimodal, so (B) is satisfied and $\mathfrak{p}$ is good.

If (c) holds, then, since $c>0$, the number of blocks is odd. The conditions that $\max \mathcal{D}=c+1$ and that this maximum value occurs once in $\mathcal{D}$ imply that the elements of $\mathcal{D}$ can be ordered so that the resulting list of block lengths is of the form \eqref{e:typeD-nonunimodal} with $b_1\leq\cdots\leq b_t$ and $s$ odd. Since $c$ is even and $b_t=\max \mathcal{D}=c+1$, we deduce that $b_t$ is automatically odd. The condition that the maximum $\max \mathcal{D}$ occurs once implies that $b_{t-1}<b_t$ if $t>1$. Thus the conditions in (C) are satisfied, and therefore $\mathfrak{p}$ is good.

Conversely, suppose that $\mathfrak{p}$ is good. Choose a nice standard parabolic $\p_T$ whose standard Levi is Weyl-conjugate to that of $\mathfrak{p}$, and use its block length datum $(\mathcal{D};c)$, with the Baur--Wallach convention for the middle block. Then the ordered block length list for $\p_T$ satisfies (A), (B), or (C). If (A) is satisfied, then $(\mathcal{D};c)$ satisfies (a). Likewise, if (B) is satisfied, then (b) holds. Finally, suppose that (C) is satisfied by the list of block lengths after choosing an ordering of $\mathcal{D}$. If $s$ is odd, then $c>0$ and the other conditions imply that (c) holds, as in the proof of \textup{(ii)}. If $s$ is even, then $c=0$, and the condition that each odd block length occurs exactly twice implies that (a) holds. This completes the proof of \textup{(iv)}.
\end{proof}

Recall that the $2^n$ subsets of $\Delta$ parametrize the standard parabolic subgroups of a simple group of rank $n$. Applying Theorem~\ref{thm:classical} to these subsets gives the following numbers of good standard parabolic subgroups in low rank. We omit $D_3$ from the table, as $D_3\simeq A_3$.
\[
\begin{array}{c|rrrrrrrrrrr}
    n&2&3&4&5&6&7&8&9&10&11&12\\ \hline
    A_n&4&8&16&32&64&128&256&512&1024&2048&4096\\
    B_n&4&7&12&21&37&68&128&243&468&907&1763\\
    C_n&4&7&13&23&45&82&159&302&589&1138&2241\\
    D_n&\text{--}&\text{--}&16&32&58&114&207&386&702&1269&2330
\end{array}
\]
It is reasonable to ask about the asymptotic proportion of good standard parabolic subgroups in each of the classical Lie types. To this end, fix one of the four classical Lie types and let $p_n$ denote the proportion of good standard parabolic subgroups in a simple group of rank $n$ of this type. One can prove the following.

\begin{proposition}\label{prop:proportions}
    The following statements hold.
    \begin{itemize}
        \item[\textup{(i)}] In type $A_n$, $p_n=1$ for all $n$.
        \item[\textup{(ii)}] In type $B_n$, $\lim_{n\to\infty}p_n=0$.
        \item[\textup{(iii)}] In type $C_n$, $\lim_{n\to\infty}p_n=\frac12$.
        \item[\textup{(iv)}] In type $D_n$, $\lim_{n\to\infty}p_n=0$.
    \end{itemize}
\end{proposition}

The table preceding Proposition~\ref{prop:proportions} illustrates how the low-rank cases compare with the limits in \textup{(ii)} and \textup{(iv)}. Precisely half of the standard parabolic subgroups in type $B_8$ are good, as are all standard parabolic subgroups in types $D_4$ and $D_5$.

\enlargethispage{1.5\baselineskip}
We briefly indicate how to prove Proposition~\ref{prop:proportions}. In types $B_n$, $C_n$, and $D_n$, choose a subset of $\Delta$ uniformly at random and let $(\mathcal{D};c)$ be a corresponding block length datum, where $c$ denotes the length of the middle block. Counting runs of consecutive simple roots shows that $c$ is bounded in probability, while each fixed odd integer $d\geq3$ occurs at least twice in $\mathcal{D}$ with probability tending to $1$. Proposition~\ref{prop:proportions} now follows from Theorem~\ref{thm:classical}, as $c=0$ for precisely half of the subsets in type $C_n$.

\subsection{Exceptional types}\label{subsec:exceptional-parabolics}
We now determine the good subsets of $\Delta$ in each of the exceptional Lie types. To this end, we identify each simple root $\alpha_i$ with the corresponding node $i$ of the Dynkin diagram of $\g$. The \emph{type} of a subset $\Sigma\mathrel{\subset}\Delta$ is the Dynkin type of the subdiagram induced by $\Sigma$.

Following Baur and Wallach \cite[Section~1.2]{BW}, we associate to each subset $\Sigma\mathrel{\subset}\Delta$ a binary string $b_1\cdots b_r$, where $r$ is the rank of $\g$ and
\[
b_i\coloneqq\tfrac12\alpha_i(H_\Sigma)=
\begin{cases}
0 & \text{if }\alpha_i\in\Sigma,\\
1 & \text{if }\alpha_i\notin\Sigma
\end{cases}
\]
for all $i\in\{1,\ldots,r\}$. One recovers $\Sigma$ from the string $b_1\cdots b_r$ by taking
\[
\Sigma=\{\alpha_i:1\leq i\leq r,\ b_i=0\}.
\]
We call a binary string \emph{good} if the corresponding subset of $\Delta$ is good.

For ease of reference, we give the Dynkin diagrams of types $G_2$, $F_4$, and $E_8$ below.
\[
\begin{tikzpicture}[x=0.9cm,y=0.67cm,baseline=(g.base),every node/.style={inner sep=2.5pt}]
\node at (-0.95,0) {$G_2$};
\node (g) at (0,0) {$1$};
\node (h) at (1,0) {$2$};
\foreach \v in {-2pt,0pt,2pt} \draw ([yshift=\v]g.east) -- ([yshift=\v]h.west);
\draw[thick] (0.63,0.23) -- (0.37,0) -- (0.63,-0.23);
\end{tikzpicture}
\qquad
\begin{tikzpicture}[x=0.9cm,y=0.67cm,baseline=(a.base),every node/.style={inner sep=2.5pt}]
\node at (-0.95,0) {$F_4$};
\node (a) at (0,0) {$1$};
\node (b) at (1,0) {$2$};
\node (c) at (2,0) {$3$};
\node (d) at (3,0) {$4$};
\draw (a) -- (b) (c) -- (d);
\foreach \v in {-1pt,1pt} \draw ([yshift=\v]b.east) -- ([yshift=\v]c.west);
\draw[thick] (1.37,0.23) -- (1.63,0) -- (1.37,-0.23);
\end{tikzpicture}
\qquad
{\begin{tikzpicture}[x=0.9cm,y=0.67cm,baseline=(four.base),every node/.style={inner sep=2.5pt}]
    \node at (-0.95,0) {$E_8$};
    \node (one) at (0,0) {$1$};
    \node (three) at (1,0) {$3$};
    \node (four) at (2,0) {$4$};
    \node (two) at (2,1) {$2$};
    \node (five) at (3,0) {$5$};
    \node (six) at (4,0) {$6$};
    \node (seven) at (5,0) {$7$};
    \node (eight) at (6,0) {$8$};
    \draw (one) -- (three) (three) -- (four) (four) -- (two) (four) -- (five) (five) -- (six) (six) -- (seven) (seven) -- (eight);
    \end{tikzpicture}}
\]
The arrows point towards the short simple roots. For each $r\in\{6,7\}$, the Dynkin diagram of type $E_r$ is the subdiagram of that of type $E_8$ induced by the nodes $1,\ldots,r$.

To determine which $\p_T$ are nice, we use \cite[Theorem~7.1]{EK} and the weighted Dynkin diagrams in \cite[Appendix~A, Tables~2--3]{deGraaf} in types $G_2$ and $F_4$, and the lists of Baur and Wallach \cite[Section~1.2]{BW}, \cite{BWe} in types $E_6$, $E_7$, and $E_8$. The Weyl conjugacy condition in Proposition~\ref{prop:nice} can be checked using \cite[Proposition~3.2]{Richardson}. One can prove the following.

\begin{theorem}\label{thm:exceptional}
    Suppose that $\g$ is simple of exceptional type. The following lists specify the good subsets of $\Delta$.
    \begin{itemize}
        \item[\textup{(i)}] In type $G_2$, the good subsets are $\emptyset,\{1\},\Delta$.
        \item[\textup{(ii)}] In type $F_4$, the good strings are
        \[
        0000,\quad 0001,\quad 0100,\quad 0101,\quad 0110,\quad 1000,\quad
        1010,\quad 1100,\quad 1101,\quad 1110,\quad\text{and}\quad 1111.
        \]
        \item[\textup{(iii)}] In type $E_6$, every subset is good except those of type $A_2$.
        \item[\textup{(iv)}] In type $E_7$, a subset $\Sigma\subset\Delta$ is good if and only if one of the following conditions holds.
        \begin{itemize}
            \item[\textup{(a)}] The type of $\Sigma$ is distinct from $A_2$, $A_3$, $2A_2$, $A_5$, and $A_1+A_3$.
            \item[\textup{(b)}] $\Sigma=\{2,4,5,6,7\}$.
            \item[\textup{(c)}] $\Sigma=\{2,4,5,7\}$ or $\Sigma=\{2,5,6,7\}$.
        \end{itemize}
        \item[\textup{(v)}] In type $E_8$, every subset is good except those of the types listed below.
        \[
        \begin{gathered}
            A_2,\ A_3,\ A_4,\ A_5,\qquad A_1+A_j\quad(2\leq j\leq6),\\
            2A_2,\quad 2A_1+A_3,\quad A_1+A_2+A_4,\quad\text{and}\quad 2A_3.
        \end{gathered}
        \]
    \end{itemize}
\end{theorem}

The following table counts the good standard parabolic subgroups $P_\Sigma$ in Theorem~\ref{thm:exceptional} according to $|\Sigma|$. The second column gives the number of subsets $T\subset\Delta$ for which $\p_T$ is nice. The last column gives the number of conjugacy classes of Levi factors of good parabolics out of all conjugacy classes of Levi factors.
\[
\begin{array}{c|r|rrrrrrrrr|rr|c}
    &&\multicolumn{9}{c|}{|\Sigma|}&\multicolumn{2}{c|}{\text{Parabolics}}&\\
    \text{Type}&\text{Nice }\p_T&0&1&2&3&4&5&6&7&8&\text{Good}&\text{All}&\text{Levi classes}\\ \hline
    G_2&3&1&1&1&&&&&&&3&4&3/4\\
    F_4&8&1&2&4&3&1&&&&&11&16&8/12\\
    E_6&30&1&6&10&20&15&6&1&&&59&64&16/17\\
    E_7&29&1&7&15&29&22&19&7&1&&101&128&27/32\\
    E_8&28&1&8&21&21&36&30&23&6&1&147&256&28/41
\end{array}
\]
More than half of the standard parabolic subgroups are good in each exceptional Lie type.

\enlargethispage{3\baselineskip}
We briefly indicate how to prove Theorem~\ref{thm:exceptional}. Using the algorithm in \cite[Section~3]{Richardson}, one partitions the subsets of $\Delta$ according to the Weyl conjugacy classes of their Levi root subsystems. By Proposition~\ref{prop:nice}, a subset is good if and only if it belongs to a class containing some $T\subset\Delta$ for which $\p_T$ is nice.

	\section{Examples}\label{sec:examples}
	
	We begin in Section~\ref{subsec:borel-example} with the case of a Borel subgroup. An explicit calculation for $G=\SL_2$ gives a finite \'etale cover of degree two over the regular semisimple locus of the equivariant Slodowy slice. In Section~\ref{subsec:type-a-examples}, we describe $\lev^\circ$ in type~$A$ in terms of the spectra of the Levi blocks and construct an \'etale morphism for a subregular element of $\slie_3$. We also give an example in $\slie_5$ in which obtaining an \'etale morphism requires that $Q\ne P$. Section~\ref{subsec:so-seven-example} treats a Levi subalgebra of $\mathfrak{so}_7$ isomorphic to $\mathfrak{gl}_3$. We show that the resulting morphism is a holomorphic symplectic immersion of complex codimension four, and that this Levi subalgebra cannot occur as the degree-zero part of any good grading.
	
	\subsection{Borel subgroups and the rank-one morphism}\label{subsec:borel-example}
	Let $B\subset G$ be a Borel subgroup with unipotent radical $U_B$, and consider the associated base affine space $G/U_B$. Choose a Cartan subalgebra $\mathfrak t\subset\operatorname{Lie}(B)$ and a principal $\slie_2$-triple $(e,h,f)\in\g^{\times 3}$ with $e\in\operatorname{Lie}(U_B)$ and $h\in\mathfrak t$. The Dynkin grading of $(e,h,f)$ is even and good, with degree-zero part $\mathfrak t$. Since each simple root takes the value two on $h$, this grading coincides with the standard even grading associated to $B$ and the maximal torus with Lie algebra $\mathfrak t$. Let $\mathfrak t_{\mathrm{reg}}$ denote the complement of the root hyperplanes in $\mathfrak t$. Since $\mathfrak t^\circ=\mathfrak t_{\mathrm{reg}}$, the open embedding $\iota_B$ gives $T^*(G/U_B)^\circ\simeq G\times\mathfrak t_{\mathrm{reg}}$. 

	To compute $\phi$ in \eqref{eq:slice-map} in rank one, take $G\coloneqq\SL_2$ and $B$ upper-triangular. In the Main Theorem, take $P=Q=B$ and let $L$ be the diagonal maximal torus of $\SL_2$. Write $E_{ij}$ for the matrix unit in position $(i,j)$. Set $e\coloneqq E_{12}$, $f\coloneqq E_{21}$, and $x\coloneqq\operatorname{diag}(t,-t)$ with $t\in\C^\times$. Write $\mathbf 1$ for the identity matrix. Equations~\eqref{e:def-ell} and~\eqref{e:def-k} give
	\[
	\ell(x)=\mathbf 1-\frac{1}{2t}E_{12}\qquad\text{and}\qquad k(x)=\mathbf 1+tE_{21}.
	\]
	Set $m(x)\coloneqq k(x)\ell(x)$. Matrix multiplication gives $\Ad_{m(x)}x=e+t^2f$. For $g\in\SL_2$, set $a\coloneqq gm(x)^{-1}$. Use $(a,t)\in\SL_2\times\C^\times$ as coordinates on the domain of $\phi$. In these coordinates, $\phi$ sends $(a,t)$ to $(a,e+t^2f)$. The image of $\phi$ is the regular semisimple locus $\SL_2\times\{e+sf:s\in\C^\times\}$ of the equivariant principal Slodowy slice. Over this locus, $\phi$ is a finite \'etale cover of degree two. The two points in the fiber over $(a,e+sf)$ correspond to the two square roots of $s$.
	
	\subsection{Parabolics in type \texorpdfstring{$A$}{A}}\label{subsec:type-a-examples}
	
	Suppose that $\g=\slie_N$. Fix a parabolic subgroup $P\subset G$ with Levi subalgebra $\lev$ and associated parabolic base affine space $G/U_P$. Choose a decomposition $\C^N=V_1\oplus\cdots\oplus V_m$ for which $\lev$ is the traceless part of $\bigoplus_i\End(V_i)$. To determine whether a block-diagonal element $x\coloneqq(x_1,\ldots,x_m)\in\lev$ belongs to $\lev^{\circ}$, consider the action of $\ad_x$ on the off-diagonal blocks. For distinct $i,j\in\{1,\ldots,m\}$, this action on $\Hom(V_j,V_i)$ is $A\mapsto x_iA-Ax_j$. The eigenvalues of this endomorphism are the differences of eigenvalues of $x_i$ and $x_j$. It follows that $x\in\lev^{\circ}$ precisely when the spectra of distinct blocks are disjoint. Eigenvalues may repeat within a block. Suppose that $\dim V_i>1$ for some $i$. Choose pairwise distinct $\lambda_1,\ldots,\lambda_m\in\mathbb C$ satisfying $\sum_{j=1}^m\lambda_j\dim V_j=0$, and set $x_j\coloneqq\lambda_j\,\mathrm{id}_{V_j}$ for all $j$. Then $[1:x]\in T^*(G/U_P)^\circ$ even though $\pi_{\lev}([1:x])=x$ is not regular in $\lev$.
	
	\begin{example}
		Take $\g\coloneqq\slie_3$ and let $\lev$ consist of block-diagonal matrices with blocks of size $2\times 2$ and $1\times 1$. Consider the $\slie_2$-triple $(e,h,f)\in\g^{\times 3}$ given by
		\[ e\coloneqq\begin{pmatrix}0&0&1\\0&0&0\\0&0&0\end{pmatrix}=E_{13}, \quad h\coloneqq\begin{pmatrix}1&0&0\\0&0&0\\0&0&-1\end{pmatrix}, \quad\text{and}\quad f\coloneqq\begin{pmatrix}0&0&0\\0&0&0\\1&0&0\end{pmatrix}=E_{31}.\]
		Let $\mathfrak q\subset\g$ be the block upper-triangular parabolic subalgebra with Levi factor $\lev$. We take the parabolic subgroup $Q\subset G$ with Lie algebra $\mathfrak q$ as the auxiliary parabolic in the Main Theorem. Let $L$ be the common Levi factor of $P$ and $Q$ with Lie algebra $\lev$. In the standard even grading associated to $Q$ and $L$, we have $\g(0)=\lev$ and $\g(2)=\un_Q=\operatorname{span}\{E_{13},E_{23}\}$. The triple $(e,h,f)$ is therefore homogeneous of degrees $2$, $0$, and $-2$, respectively. Since $[h,e]=2e$ and $[E_{21},e]=E_{23}$, we have $[\mathfrak q,e]=\un_Q$. It follows that $e$ is Richardson for $Q$. By Theorem~\ref{thm:main}\textup{(ii)}, the morphism $\Phi_P$ to the equivariant Slodowy slice associated to the subregular element $E_{13}$ is \'etale.
	\end{example}
	
	\begingroup
	\begin{example}\label{ex:auxiliary-parabolic}
		The choice of $Q$ in the Main Theorem is essential. Let $G\coloneqq\SL_5$ and let $P\subset G$ be the standard parabolic subgroup with block lengths $(2,1,2)$. By \cite[Theorem~1.1]{BW}, the Lie algebra of $P$ is not nice, while that of the standard parabolic subgroup with block lengths $(1,2,2)$ is nice. Fix a Levi factor $L$ of $P$. Conjugating the latter parabolic subgroup, we obtain a parabolic subgroup $Q$ with Levi factor $L$. A Richardson element for $Q$ in the degree-two component of the standard even grading associated to $Q$ and $L$ therefore gives an \'etale morphism on $T^*(G/U_P)^\circ$, while no such choice is possible with $Q=P$.
	\end{example}
	\endgroup

	\subsection{Example: \texorpdfstring{$\mathfrak{so}_7$}{so7}}\label{subsec:so-seven-example}
	Take $\g\coloneqq\mathfrak{so}_7$ and fix a Cartan subalgebra $\mathfrak h\subset\g$. Choose a basis $\varepsilon_1,\varepsilon_2,\varepsilon_3$ of $\mathfrak h^*$ in which the root system takes the form
	\[ R=\{\pm \varepsilon_i,\pm \varepsilon_i\pm \varepsilon_j\mid i,j\in \{1,2,3\}, i\ne j\}.\]
	Choose a root $\slie_2$-triple $(e,h,f)\in\g^{\times 3}$ associated to $\varepsilon_1+\varepsilon_2$. Its root vectors satisfy
	\[ e\in \g_{\varepsilon_1+\varepsilon_2}\quad\text{and}\quad f\in \g_{-\varepsilon_1-\varepsilon_2}, \]
	and the bracket is the corresponding coroot
	\[ [e,f]=h\coloneqq(\varepsilon_1+\varepsilon_2)^\vee.\]
	For a root $\alpha$ and $\beta\in\mathfrak h^*$, one has $\beta(\alpha^\vee)=2(\beta,\alpha)/(\alpha,\alpha)$ for the pairing $(\varepsilon_i,\varepsilon_j)\coloneqq\delta_{ij}$. It follows that $h\in\mathfrak h$ is the unique element such that
	\[ \varepsilon_1(h)=1=\varepsilon_2(h)\quad\text{and}\quad \varepsilon_3(h)=0.\]

	\begingroup
	Let $Z\in\mathfrak h$ be the unique element satisfying $\varepsilon_i(Z)=1$ for all $1\leq i\leq3$. \begingroup
	To distinguish the gradings defined by $2Z$ and $h$, set
	\[
	\g(j;2Z)\coloneqq\ker(\ad_{2Z}-j\,\mathrm{id}_{\g})\qquad\text{and}\qquad
	\g(j;h)\coloneqq\ker(\ad_h-j\,\mathrm{id}_{\g})
	\]
	for all $j\in\Z$.\endgroup{} With respect to the simple roots $\varepsilon_1-\varepsilon_2$, $\varepsilon_2-\varepsilon_3$, and $\varepsilon_3$, the grading element $2Z$ has labels $0$, $0$, and $2$, respectively. This is the standard even grading associated to the parabolic subgroup $Q$ and Levi factor $L$ with Lie algebras $\mathfrak q=\bigoplus_{j\geq0}\g(j;2Z)$ and $\lev=\g(0;2Z)$, respectively. We have
	\[
	\lev=\mathfrak h\oplus\bigoplus_{i\ne j}\g_{\varepsilon_i-\varepsilon_j},\qquad
	\g(2;2Z)=\bigoplus_{i=1}^3\g_{\varepsilon_i},\qquad\text{and}\qquad
	\g(4;2Z)=\bigoplus_{i<j}\g_{\varepsilon_i+\varepsilon_j},
	\]
	where $i$ and $j$ range over $\{1,2,3\}$. In particular, $e\in\g(4;2Z)$, $h\in\g(0;2Z)$, and $f\in\g(-4;2Z)$. Taking $P=Q$ in Theorem~\ref{thm:main}\textup{(i)} gives a symplectic morphism $\phi$ from $G\times\lev^\circ$ to $G\times(e+\g_f)$. Since $d=4$, part~\textup{(ii)} implies that neither $\Phi_P$ nor $\phi$ is \'etale.

	To compute the codimension of this holomorphic symplectic immersion, we use the Dynkin grading of $(e,h,f)$. Evaluating the roots on $h$ gives four roots of degree zero, namely $\pm(\varepsilon_1-\varepsilon_2)$ and $\pm\varepsilon_3$, and six of degree one, namely $\varepsilon_i$ and $\varepsilon_i\pm\varepsilon_3$ for $i=1,2$. The corresponding eigenspaces $\g(0;h)$ and $\g(1;h)$ therefore have dimensions $7$ and $6$, respectively.
	\endgroup
	Each irreducible $\slie_2$-summand of $\g$ contains exactly one of the weights $0$ and $1$ with multiplicity one. The lowest weight space of each summand contributes one dimension to $\g_f$. It follows that
	\[
	\dim\g_f=\dim\g(0;h)+\dim\g(1;h)=7+6=13\qquad\text{and}\qquad \dim\lev=\dim\g(0;2Z)=9.
	\]
	The differential of $\phi$ is injective at every point of $G\times\lev^\circ$. It follows that $\phi$ is a holomorphic symplectic immersion of complex codimension four.
	
	Theorem~\ref{thm:classical}\textup{(ii)} already rules out an even good grading with degree-zero part $\lev$, as $\mathcal{D}=\{3\}$ and $c=1$. The following observation extends this obstruction to arbitrary good gradings.
	\begin{proposition} 
		No good grading of $\mathfrak{so}_7$ has degree-zero component $\lev$. 
	\end{proposition}
	\begin{proof}
		Comparison with the standard root system of type $A_2$ gives $\lev\simeq\mathfrak{gl}_3$. Its center is spanned by $Z$. Suppose that $\g=\bigoplus_j\g'(j)$ is a grading good for $e'\in\g'(2)$ with $\g'(0)=\lev$. The grading element belongs to the center of $\lev$ and hence has the form $kZ$ for some $k\in\C$. The graded pieces are $\g'(j)=\ker(\ad_{kZ}-j\,\mathrm{id}_{\g})$ for all $j\in\Z$. The root $\varepsilon_1$ has degree $\varepsilon_1(kZ)=k$, implying that $k\in\Z$. Since $\lev\ne\g$, the grading is non-trivial. The injectivity and surjectivity conditions on $\ad_{e'}$ in \eqref{eq:good} then require $e'\ne0$. It follows that $k\alpha(Z)=2$ for some root $\alpha$. The root values $\alpha(Z)$ are integers, implying that $k$ divides $2$. The Weyl group element acting by $-1$ on $\mathfrak h$ preserves the root subsystem of $\lev$ and exchanges $kZ$ and $-kZ$. It therefore suffices to rule out $k=1$ and $k=2$.
		
		Suppose first that $k=1$. Then $e'$ belongs to
		\[ \g'(2)=\bigoplus_{i<j} \g_{\varepsilon_i+\varepsilon_j}.\]
		The graded pieces in degrees $-1$ and $1$ are
		\[ \g'(-1)=\bigoplus_i \g_{-\varepsilon_i}\quad\text{and}\quad \g'(1)=\bigoplus_i \g_{\varepsilon_i}. \]
		By \eqref{eq:good}, the restriction of $\ad_{e'}$ to $\g'(-1)$ must be an isomorphism onto $\g'(1)$. The trace pairing identifies $\g'(1)$ with $\g'(-1)^*$. Under this identification, the isomorphism $\ad_{e'}:\g'(-1)\longrightarrow\g'(1)$ corresponds to the non-degenerate skew-symmetric form
	\[
	\varpi'_{\mathrm{tr}}(x,y)\coloneqq\operatorname{tr}(e'[x,y])=\operatorname{tr}([e',x]y),\qquad x,y\in\g'(-1).
	\] Since $\dim\g'(-1)=3$, every skew-symmetric form on $\g'(-1)$ is degenerate. This rules out $k=1$.
		
		Now suppose that $k=2$. Then $e'$ belongs to
		\[ \g'(2)=\bigoplus_i \g_{\varepsilon_i}.\]
		The codomain of $\ad_{e'}$ on $\g'(2)$ is
		\[ \g'(4)=\bigoplus_{i<j} \g_{\varepsilon_i+\varepsilon_j}.\]
		Equation~\eqref{eq:good} requires $\ad_{e'}\colon \g'(2)\longrightarrow \g'(4)$ to be surjective. The kernel of $\ad_{e'}$ on $\g'(2)$ contains $e'\ne0$. Since $\dim\g'(2)=\dim\g'(4)=3$, this contradicts surjectivity and rules out $k=2$.
	\end{proof}

	\begingroup
	\section*{AI Declaration}

	Most of the principal ideas and proofs in this manuscript were developed independently of AI, at a time when it was far less common to incorporate AI into mathematics research. Our AI-independent results include the construction of the symplectic open embedding of Section~\ref{sec:chart}, the construction of a symplectic morphism to an equivariant Slodowy slice by means of the cotangent lift of right translation, the connection with good gradings, and results in Lie type~$A$.
	At a later stage of the work, the authors used OpenAI's GPT models (Sol and Astra, versions 6.2 and 6.3) to explore slight generalizations of original constructions, refine the hypotheses of the Main Theorem, develop additional examples, and assist with the classification of good parabolic subgroups in the remaining Lie types. These tools were also used for double-checking certain proofs, and in preparing and revising the manuscript. The authors take full responsibility for the mathematical content of this manuscript.
	\endgroup


\begin{thebibliography}{99}
		\bibitem{BW}
		K.~Baur and N.~Wallach, \emph{Nice parabolic subalgebras of reductive Lie algebras}, Represent. Theory \textbf{9} (2005), 1--29. Corrected version: \arxiv{math/0409295v2}.
		\bibitem{BWe}
		K.~Baur and N.~Wallach, \emph{Erratum: Nice parabolic subalgebras of reductive Lie algebras}, Represent. Theory \textbf{9} (2005), 267.
		\bibitem{Bielawski}
		R.~Bielawski, \emph{Hyperk\"ahler structures and group actions}, J. London Math. Soc. (2) \textbf{55} (1997), 400--414.
		\bibitem{BielawskiOrbits}
		R.~Bielawski, \emph{Slices to sums of adjoint orbits, the Atiyah--Hitchin manifold, and Hilbert schemes of points}, Complex Manifolds \textbf{4} (2017), 16--36.
		\bibitem{BiquardNahm}
		O.~Biquard, \emph{Sur les \'equations de Nahm et la structure de Poisson des alg\`ebres de Lie semi-simples complexes}, Math. Ann. \textbf{304} (1996), 253--276.
		\bibitem{BiquardTwistors}
		O.~Biquard, \emph{Twisteurs des orbites coadjointes et m\'etriques hyper-pseudok\"ahl\'eriennes}, Bull. Soc. Math. France \textbf{126} (1998), 79--105.
		\bibitem{BiquardGauduchon}
		O.~Biquard and P.~Gauduchon, \emph{G\'eom\'etrie hyperk\"ahl\'erienne des espaces hermitiens sym\'etriques complexifi\'es}, S\'emin. Th\'eor. Spectr. G\'eom. \textbf{16} (1997--1998), 127--173.
		\bibitem{BiswasWong}
		I.~Biswas and M.~L. Wong, \emph{The universal connection for principal bundles over homogeneous spaces and twistor space of coadjoint orbits}, Doc. Math. \textbf{23} (2018), 77--115.
		\bibitem{BDGHZ}
		A.~Bourget, A.~Dancer, J.~F. Grimminger, A.~Hanany, and Z.~Zhong, \emph{Partial implosions and quivers}, J. High Energy Phys. (2022), no.~7, Paper No.~49.
		\bibitem{BFN}
		A.~Braverman, M.~Finkelberg, and H.~Nakajima, \emph{Towards a mathematical definition of Coulomb branches of $3$-dimensional $\mathcal N=4$ gauge theories, II}, Adv. Theor. Math. Phys. \textbf{22} (2018), 1071--1147.
		\bibitem{BK}
		J.~Brundan and A.~Kleshchev, \emph{Shifted Yangians and finite $W$-algebras}, Adv. Math. \textbf{200} (2006), 136--195.
		\bibitem{Burns}
		D.~Burns, \emph{Some examples of the twistor construction}, in \emph{Contributions to Several Complex Variables}, Aspects Math., E9, Vieweg, Braunschweig, 1986, 51--67.
		\bibitem{CrooksToda}
		P.~Crooks, \emph{Kostant--Toda lattices and the universal centralizer}, J. Geom. Phys. \textbf{150} (2020), \href{https://doi.org/10.1016/j.geomphys.2020.103595}{103595}.
		\bibitem{CGL}
		P.~Crooks, R.~Goldin, and Y.~Loizides, \emph{Slices for reductive group actions in algebraic and holomorphic symplectic geometry}, \arxiv{2512.02956v2} (2026).
		\bibitem{CMTQFT}
		P.~Crooks and M.~Mayrand, \emph{Grothendieck--Springer resolutions and TQFTs}, Canad. J. Math., First View (2026), 1--44, \href{https://doi.org/10.4153/S0008414X26102417}{doi:10.4153/S0008414X26102417}.
		\bibitem{CMImplosion}
		P.~Crooks and M.~Mayrand, \emph{Universal hyperk\"ahler implosion and the cotangent bundle of the basic affine space}, arXiv preprint~(2026).
		\bibitem{CvP}
		P.~Crooks and M.~van Pruijssen, \emph{An application of spherical geometry to hyperk\"ahler slices}, Canad. J. Math. \textbf{73} (2021), 687--716.
		\bibitem{DHK}
		A.~Dancer, A.~Hanany, and F.~Kirwan, \emph{Symplectic duality and implosions}, Adv. Theor. Math. Phys. \textbf{25} (2021), 1367--1387.
		\bibitem{DKM}
		A.~Dancer, F.~Kirwan, and J.~Martens, \emph{Implosion, contraction and Moore--Tachikawa}, Internat. J. Math. \textbf{35} (2024), 2441004.
		\bibitem{DKR}
		A.~Dancer, F.~Kirwan, and M.~R\"oser, \emph{Hyperk\"ahler implosion and Nahm's equations}, Comm. Math. Phys. \textbf{342} (2016), 251--301.
		\bibitem{DKS}
		A.~Dancer, F.~Kirwan, and A.~Swann, \emph{Implosion for hyperk\"ahler manifolds}, Compos. Math. \textbf{149} (2013), 1592--1630.
		\bibitem{DS}
		A.~Dancer and A.~Swann, \emph{Hyperk\"ahler metrics associated to compact Lie groups}, Math. Proc. Cambridge Philos. Soc. \textbf{120} (1996), 61--69.
		\bibitem{deGraaf}
		W.~A. de Graaf, \emph{Computing with nilpotent orbits in simple Lie algebras of exceptional type}, LMS J. Comput. Math. \textbf{11} (2008), 280--297.
		\bibitem{EK}
		A.~G. Elashvili and V.~G. Kac, \emph{Classification of good gradings of simple Lie algebras}, in \emph{Lie groups and invariant theory}, Amer. Math. Soc. Transl. Ser.~2, vol.~213, Amer. Math. Soc., Providence, RI, 2005, 85--104.
		\bibitem{GG}
		W.~L. Gan and V.~Ginzburg, \emph{Quantization of Slodowy slices}, Int. Math. Res. Not. IMRN (2002), no.~5, 243--255.
		\bibitem{Gannon}
		T.~Gannon, \emph{The cotangent bundle of $G/U_P$ and Kostant--Whittaker descent}, Int. Math. Res. Not. IMRN (2025), no.~2, \href{https://doi.org/10.1093/imrn/rnae285}{rnae285}.
        \addtolength{\baselineskip}{-0.85pt}
		\bibitem{GW}
		T.~Gannon and B.~Webster, \emph{Functoriality of Coulomb branches}, \arxiv{2501.09962} (2025).
	\bibitem{GK}
		V.~Ginzburg and D.~Kazhdan, \emph{Differential operators on $G/U$ and the Gelfand--Graev action}, Adv. Math. \textbf{403} (2022), \href{https://doi.org/10.1016/j.aim.2022.108368}{108368}.
		\bibitem{SGA1}
		A.~Grothendieck (dir.), \emph{Rev\^etements \'etales et groupe fondamental (SGA~1)}, Lecture Notes in Math., vol.~224, Springer-Verlag, Berlin--New York, 1971.
		\bibitem{Hesselink}
		W.~H. Hesselink, \emph{Polarizations in the classical groups}, Math. Z. \textbf{160} (1978), 217--234.
		\bibitem{HKLR}
		N.~J. Hitchin, A.~Karlhede, U.~Lindstr\"om, and M.~Ro\v{c}ek, \emph{Hyperk\"ahler metrics and supersymmetry}, Comm. Math. Phys. \textbf{108} (1987), 535--589.
		\bibitem{Kamnitzer}
		J.~Kamnitzer, \emph{Symplectic resolutions, symplectic duality, and Coulomb branches}, Bull. Lond. Math. Soc. \textbf{54} (2022), 1515--1551.
		\bibitem{Kostant}
		B.~Kostant, \emph{Lie group representations on polynomial rings}, Amer. J. Math. \textbf{85} (1963), 327--404.
		\bibitem{Kovalev}
		A.~G. Kovalev, \emph{Nahm's equations and complex adjoint orbits}, Quart. J. Math. Oxford Ser. (2) \textbf{47} (1996), 41--58.
		\bibitem{Kronheimer}
		P.~B. Kronheimer, \emph{A hyperk\"ahler structure on the cotangent bundle of a complex Lie group}, preprint (1988), \arxiv{math/0409253}.
		\bibitem{KronheimerCoadjoint}
		P.~B. Kronheimer, \emph{A hyper-K\"ahlerian structure on coadjoint orbits of a semisimple complex group}, J. London Math. Soc. (2) \textbf{42} (1990), 193--208.
		\bibitem{KronheimerNilpotent}
		P.~B. Kronheimer, \emph{Instantons and the geometry of the nilpotent variety}, J. Differential Geom. \textbf{32} (1990), 473--490.
		\begingroup
		\bibitem{MMOPR}
		J.~E. Marsden, G.~Misio{\l}ek, J.-P. Ortega, M.~Perlmutter, and T.~S. Ratiu, \emph{Hamiltonian reduction by stages}, Lecture Notes in Math., vol.~1913, Springer, Berlin, 2007.
		\endgroup
		\enlargethispage{1.5\baselineskip}
		\bibitem{Richardson}
		R.~W. Richardson, \emph{Conjugacy classes of involutions in Coxeter groups}, Bull. Austral. Math. Soc. \textbf{26} (1982), 1--15.
		\bibitem{Rosenlicht}
		M.~Rosenlicht, \emph{On quotient varieties and the affine embedding of certain homogeneous spaces}, Trans. Amer. Math. Soc. \textbf{101} (1961), 211--223.
		\bibitem{Slodowy}
		P.~Slodowy, \emph{Simple singularities and simple algebraic groups}, Lecture Notes in Math., vol.~815, Springer-Verlag, Berlin, 1980, \href{https://doi.org/10.1007/BFb0090294}{doi:10.1007/BFb0090294}.
		\bibitem{TauvelYu}
		P.~Tauvel and R.~W.~T. Yu, \emph{Lie algebras and algebraic groups}, Springer Monogr. Math., Springer-Verlag, Berlin, 2005.
	\end{thebibliography}
\end{document}